\documentclass[11pt]{article}

\usepackage{geometry}
\usepackage{latexsym}
\usepackage{mathrsfs}
\usepackage{amsfonts}
\usepackage{amssymb}
\usepackage{subfigure}
\usepackage{graphicx}
\usepackage{adjustbox}
\usepackage{tikz}
\usetikzlibrary{arrows.meta,positioning,calc,fit,backgrounds,decorations.pathreplacing}
\usepackage{pgfplots}
\pgfplotsset{compat=1.18}
\usepgfplotslibrary{groupplots}
\usepackage{epstopdf}
\usepackage{float}
\usepackage{multirow}
\usepackage{booktabs}
\usepackage{longtable}
\usepackage{threeparttable}
\usepackage{bm}
\usepackage{amsmath}
\usepackage{amsthm}
\usepackage{color}
\usepackage[subnum]{cases}
\usepackage{rotating}
\usepackage{enumitem}
\usepackage{accents}
\usepackage{algorithm}
\usepackage{algorithmic}

\usepackage{mathtools}
\usepackage{caption}
\usepackage{url}
\usepackage[numbers]{natbib}
\definecolor{cMu}{HTML}{1F77B4}
\definecolor{cNu}{HTML}{FF7F0E}
\definecolor{cHi}{HTML}{D62728}
\definecolor{cOut}{HTML}{2CA02C}
\tikzset{
  lab/.style={font=\scriptsize,text=black!80},
  arr/.style={->,line width=0.7pt,draw=black!75},
  munode/.style={circle,draw=cMu,fill=cMu!25,line width=0.7pt,inner sep=1.8pt},
  nunode/.style={circle,draw=cNu,fill=cNu!25,line width=0.7pt,inner sep=1.8pt},
  muedge/.style={draw=cMu,line width=0.7pt},
  nuedge/.style={draw=cNu,line width=0.7pt},
  hibox/.style={draw=cHi,line width=0.8pt,fill=cHi!10,rounded corners=3pt,align=center,inner sep=5pt},
  outbox/.style={draw=cOut,line width=0.8pt,fill=cOut!12,rounded corners=3pt,align=center,inner sep=5pt},
}
\newcommand{\gridbg}[5]{%
  \fill[black!6] (#1,#2) rectangle ++({#3*#5},{#4*#5});}
\newcommand{\gridfg}[5]{%
  \draw[white,line width=1.0pt,shift={(#1,#2)},step=#5] (0,0) grid ({#3*#5},{#4*#5});}

\makeatletter
\@addtoreset{equation}{section}
\makeatother

\def \beginproof{\par\noindent {\bf Proof.}\ }
\def \endproof{\leavevmode\unskip\penalty9999\hbox{}\nobreak\hfill\quad\hbox{$\Box$}\vskip .5cm}

\makeatletter
\def \wideubar{\underaccent{{\cc@style\underline{\mskip15mu}}}}
\def \widebar{\accentset{{\cc@style\underline{\mskip10mu}}}}
\makeatother

\definecolor{lightgreen}{rgb}{0.1,0.5,0.1}
\usepackage[colorlinks=true,
breaklinks=true,
bookmarks=true,
urlcolor=black,
citecolor=lightgreen,
linkcolor=lightgreen,
bookmarksopen=false,
draft=false]{hyperref}

\graphicspath{{images/}}

\newcommand{\R}{\mathbb{R}}

\newcommand{\cI}{\mathcal{I}}
\newcommand{\cJ}{\mathcal{J}}

\newcommand{\cU}{\mathcal{U}}
\newcommand{\cS}{\mathcal{S}}

\newcommand{\tb}[1]{\textbf{#1}}

\newcommand{\coleq}{\coloneqq}
\newcommand{\inprod}[2]{\langle#1,\,#2\rangle}
\newcommand{\AW}{\mathrm{AW}}
\newcommand{\OT}{\mathrm{OT}}

\begin{document}

\newtheorem{property}{Property}[section]
\newtheorem{proposition}{Proposition}[section]
\newtheorem{definition}{Definition}[section]
\newtheorem{lemma}{Lemma}[section]
\newtheorem{corollary}{Corollary}[section]
\newtheorem{theorem}{Theorem}[section]
\newtheorem{remark}{Remark}[section]
\newtheorem{problem}{Problem}[section]
\newtheorem{example}{Example}[section]
\newtheorem{assumption}{Assumption}
\renewcommand*{\theassumption}{\Alph{assumption}}

\title{A Certified Lazy Dynamic Programming Method for Discrete Adapted Optimal Transport and Barycenters on Scenario Trees}
\author{
Di Hou\thanks{Department of Mathematics, National
University of Singapore, Singapore 119076 ({\tt dihou@u.nus.edu}).}
\and
Kim-Chuan Toh\thanks{Department of Mathematics, National
University of Singapore, Singapore 119076 ({\tt mattohkc@nus.edu.sg}).}
}
\date{}
\maketitle
\begin{abstract}
{
The adapted Wasserstein distance between two scenario trees is a large
linear program whose dynamic programming principle decomposes it into small optimal transport (OT)
problems, one for each pair of nodes at the same stage. Since the sizes of scenario trees grow
exponentially with the number of stages, so does the number of node pairs, and existing methods based on
this principle solve OT problems at all of them. We propose
Lazy-DPP, a certified lazy dynamic programming method that solves OT problems only at the node
pairs used by the current optimal transition plans and uses lower bounds elsewhere. We prove that
Lazy-DPP returns the optimal value and an optimal solution for any valid lower bounds.
When the lower bounds are sufficiently accurate, it solves OT problems only at the node pairs with positive mass
in an optimal solution, at most twice at each. We design an OT
solver that combines closed-form solutions, Bregman ADMM and the
transportation simplex method, and extend Lazy-DPP to adapted Wasserstein barycenters. In our experiments, Lazy-DPP is more than $9000$ times
faster than existing methods on some instances and up to $184$ times faster than the full
recursion with the same solver when the latter finishes and over $460$ times when it exceeds the
time limit. On trees built from $3\times10^6$ paths, it solves OT problems with at least two
rows and two columns at about $5.9\times10^3$ distinct node pairs instead of $7.1\times10^9$, and computes barycenters with about
$1.1\times10^9$ leaves of four trees within three minutes.
}

\end{abstract}

\noindent\textbf{Keywords.} adapted optimal transport, nested distance, adapted Wasserstein barycenter, scenario tree, dynamic programming, transportation problem, lower bound

\noindent\textbf{MSC codes.} 49Q22, 90C08, 90C39, 90C15, 65K05, 91G60

\section{Introduction}\label{sec:introduction}
\subsection{Adapted optimal transport}\label{sec:aot}
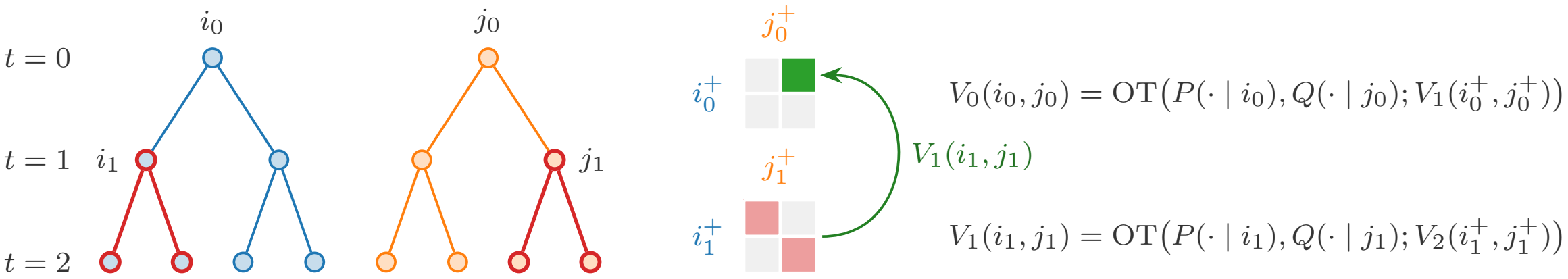
\begin{figure}[!htbp]
\centering
\adjustbox{max width=\linewidth}{\begin{tikzpicture}[font=\footnotesize,>=Stealth]
\foreach \t/\y in {0/0,1/-1.0,2/-2.0}
  \node[lab,anchor=east] at (-1.25,\y) {$t=\t$};
\begin{scope}
  \node[munode,label={[lab]above:$i_0$}] (r) at (0,0) {};
  \node[munode,draw=cHi,line width=1.1pt,label={[lab]left:$i_1$}] (a) at (-0.65,-1.0) {};
  \node[munode] (b) at (0.65,-1.0) {};
  \node[munode,draw=cHi,line width=1.1pt] (a1) at (-1.0,-2.0) {};
  \node[munode,draw=cHi,line width=1.1pt] (a2) at (-0.3,-2.0) {};
  \node[munode] (b1) at (0.3,-2.0) {};
  \node[munode] (b2) at (1.0,-2.0) {};
  \draw[muedge] (r)--(a) (r)--(b) (b)--(b1) (b)--(b2);
  \draw[muedge,draw=cHi,line width=1.0pt] (a)--(a1) (a)--(a2);
\end{scope}
\begin{scope}[xshift=2.7cm]
  \node[nunode,label={[lab]above:$j_0$}] (r2) at (0,0) {};
  \node[nunode] (c) at (-0.65,-1.0) {};
  \node[nunode,draw=cHi,line width=1.1pt,label={[lab]right:$j_1$}] (d) at (0.65,-1.0) {};
  \node[nunode] (c1) at (-1.0,-2.0) {};
  \node[nunode] (c2) at (-0.3,-2.0) {};
  \node[nunode,draw=cHi,line width=1.1pt] (d1) at (0.3,-2.0) {};
  \node[nunode,draw=cHi,line width=1.1pt] (d2) at (1.0,-2.0) {};
  \draw[nuedge] (r2)--(c) (r2)--(d) (c)--(c1) (c)--(c2);
  \draw[nuedge,draw=cHi,line width=1.0pt] (d)--(d1) (d)--(d2);
\end{scope}
\def\cs{0.36}
\begin{scope}[shift={(5.2,-2.11)}]
  \gridbg{0}{0}{2}{2}{\cs}
  \fill[cHi!45] (0,\cs) rectangle ++(\cs,\cs);
  \fill[cHi!45] (\cs,0) rectangle ++(\cs,\cs);
  \gridfg{0}{0}{2}{2}{\cs}
  \node[lab,text=cMu,anchor=east] at (-0.05,\cs) {$i_1^+$};
  \node[lab,text=cNu,anchor=south] at (\cs,2*\cs+0.02) {$j_1^+$};
  \node[lab,anchor=west] at (2*\cs+1.15,\cs) {$V_1(i_1,j_1)=\OT\big(P(\cdot\mid i_1),Q(\cdot\mid j_1);V_2(i_1^+,j_1^+)\big)$};
\end{scope}
\begin{scope}[shift={(5.2,-0.71)}]
  \gridbg{0}{0}{2}{2}{\cs}
  \fill[cOut] (\cs,\cs) rectangle ++(\cs,\cs);
  \gridfg{0}{0}{2}{2}{\cs}
  \node[lab,text=cMu,anchor=east] at (-0.05,\cs) {$i_0^+$};
  \node[lab,text=cNu,anchor=south] at (\cs,2*\cs+0.02) {$j_0^+$};
  \node[lab,anchor=west] at (2*\cs+1.15,\cs) {$V_0(i_0,j_0)=\OT\big(P(\cdot\mid i_0),Q(\cdot\mid j_0);V_1(i_0^+,j_0^+)\big)$};
\end{scope}
\draw[arr,draw=cOut!80!black] ({5.2+2*\cs+0.05},{-2.11+\cs}) to[out=0,in=0,looseness=1.6]
  node[lab,right,text=cOut!70!black]{$V_1(i_1,j_1)$} ({5.2+2*\cs+0.03},{-0.71+1.5*\cs});
\end{tikzpicture}}
\caption{The recursion~\eqref{eq:intro-dpp} on two trees with $T=2$: the OT problem at $(i_1,j_1)$
(red), the support of its optimal solution (shaded) and its value at the roots (green).}
\label{fig:intro-trees}
\end{figure}

We consider two scenario trees $X$ and $Y$ with stages $t=0,1,\ldots,T$, whose nodes
carry states in $\R^d$ and whose edges carry transition probabilities; each
path from the root to a leaf is a scenario (Figure~\ref{fig:intro-trees}). The
adapted optimal transport (OT) problem, which we abbreviate as AOT, between them is the linear
programming (LP) problem
\begin{equation}\label{eq:intro-lp}
\min\left\{\inprod{C}{\pi}\ \middle|\ \begin{aligned}
&\pi\geq0,\ \ \textstyle\sum_{i,j}\pi_{ij}=1,\\
&\pi(i,j_t)=P(i\mid i_t)\,\pi(i_t,j_t),\ \ i\in\cI_T,\ j_t\in\cJ_t,\ 0\leq t<T,\\
&\pi(i_t,j)=Q(j\mid j_t)\,\pi(i_t,j_t),\ \ i_t\in\cI_t,\ j\in\cJ_T,\ 0\leq t<T
\end{aligned}\right\},
\end{equation}
where $C$ is the matrix of the costs $C_{ij}$ between the paths of the
leaves $i$ and $j$ of the two trees and $\inprod{C}{\pi}\coleq\sum_{i,j}C_{ij}\pi_{ij}$.
Here $\cI_t$ and $\cJ_t$ are the sets of nodes of the two trees at stage
$t$, so that $\cI_T$ and $\cJ_T$ are the sets of leaves, $m\coleq|\cI_T|$ and
$n\coleq|\cJ_T|$ are the numbers of leaves, whose indices label the rows and
the columns of the matrix $\pi\in\R^{m\times n}$. We denote a
node at stage $t$ by $i_t\in\cI_t$, and for $t=T$ we simply write $i$ for the
leaf $i_T$. For a leaf $i$, $i_t$ also denotes its ancestor at stage $t$, and
we write $i\succ i_t$. The same convention applies to $j$ and $j_t$. For nodes $i_t\in\cI_t$ and $j_s\in\cJ_s$, possibly of different stages, the block sum
$\pi(i_t,j_s)\coleq\sum_{i\succ i_t,\,j\succ j_s}\pi_{ij}$ is the total probability of the leaf pairs
below the node pair $(i_t,j_s)$, so that $\pi(i,j)=\pi_{ij}$ for leaves, and $P(i\mid i_t)$ and $Q(j\mid j_t)$ are the
probabilities of reaching the leaves $i$ and $j$ from $i_t$ and $j_t$, which are
constants determined by the trees. A typical cost is
$C_{ij}=\sum_{t=1}^T\|x_{i_t}-y_{j_t}\|^r$ with $r\geq1$, where $x_{i_t}$ and $y_{j_t}$ are the states of
the ancestors of $i$ and $j$. Section~\ref{sec:setting} gives the precise
definitions.

The constraints with $t=0$ give $\pi e=p$ and $\pi^\top e=q$, where $p\in\R^m$ and $q\in\R^n$ are the
vectors of the leaf probabilities and $e$ is an all-ones vector, since
$\pi(i,j_0)=(\pi e)_i$, $P(i\mid i_0)=p_i$ and $\pi(i_0,j_0)=1$~\cite{pflug2014multistage}, so every
feasible $\pi$ is a coupling of $p$ and $q$, and without the constraints with
$t\geq1$, \eqref{eq:intro-lp} is the OT problem between $p$ and $q$. The constraints
with $t\geq1$ are called causality constraints, and the feasible points
of~\eqref{eq:intro-lp} are called bicausal
couplings~\cite{backhoff2017causal,eckstein2024computational}. The causality constraints require that, given the current node pair
$(i_t,j_t)$, each path moves to its leaves with its own conditional
probabilities, so that an optimal solution cannot match two paths using
information that one of them reveals only at a later stage~\cite[Section~1]{backhoff2022estimating}. For the cost above, the $r$-th root of the optimal
value of~\eqref{eq:intro-lp}, denoted by $\AW_r(X,Y)$, is called the nested
distance~\cite{pflug2012distance,pflug2014multistage} or the adapted Wasserstein
distance~\cite{backhoff2017causal,backhoff2020adapted,bartl2021wasserstein}, between the
processes of the two trees when different children of every node have different states.

The nested distance and the adapted Wasserstein distance have many applications in mathematical
finance and multistage stochastic optimization. The
adapted Wasserstein distance between two models of an asset price controls the differences between the
values of hedging, utility maximization and optimal stopping problems under these
models~\cite{backhoff2020adapted,bartl2023sensitivity}. The nested distance between a stochastic process
and a scenario tree bounds the error in the
optimal value of a multistage stochastic program that is solved on the tree instead of the process,
such as a portfolio or asset-liability problem, if the problem satisfies Lipschitz conditions~\cite{pflug2012distance,pflug2014multistage}. Balls in these distances serve as ambiguity sets
in distributionally robust multistage optimization~\cite{analui2014distributionally} and in the
acceptability pricing of contingent claims~\cite{glanzer2019incorporating}. The adapted Wasserstein
barycenter combines several models of the same process into one~\cite{acciaio2024multicausal}. The
distance is also used in scenario tree generation~\cite{kovacevic2015tree}, in scenario tree reduction
(STR)~\cite{horejsova2020evaluation,mimouni2024scenario}, and in the estimation and generative modelling
of time series~\cite{backhoff2022estimating,bontorno2025nested}. These uses require the distance
between scenario trees or their barycenter.

A key bottleneck in computing the nested distance is that the sizes of scenario trees grow
exponentially with the number of stages. Problem~\eqref{eq:intro-lp} has one variable per pair of leaves and can be
solved by general LP solvers~\cite{eckstein2024computational}. Its dynamic
programming principle (DPP) decomposes it into small OT problems, one for
each pair of nodes at the same stage~\cite{pflug2014multistage}. Methods that compute the optimal value
solve all these OT
problems~\cite{pflug2014multistage,pichler2022nested,qu2021entropic,bontorno2025nested},
and approximate methods use entropic
regularization~\cite{pichler2022nested,qu2021entropic,eckstein2024computational}
or neural networks~\cite{bayraktar2025fitted}. However, entropic
regularization changes the optimal value, and the number of OT problems
solved by these methods grows with the product of the tree sizes.
Pflug and Pichler~\cite[Section~9]{pflug2012distance} noted that an efficient computation of the
nested distance should reduce the number of comparisons of subtrees.
In this paper, our goal is to solve~\eqref{eq:intro-lp} without any regularization and with far
fewer OT problems.

\subsection{Algorithmic framework}\label{sec:framework}

For probability vectors $a$ and $b$ and a
cost matrix $G$, we define $\OT(a,b;G)\coleq\min\{\inprod{G}{\gamma}\mid\gamma\in\Pi(a,b)\}$ with $\Pi(a,b)\coleq\{\gamma\geq0\mid\gamma e=a,\ \gamma^\top e=b\}$.
Since the causality constraints link each node pair only with its child pairs, an optimal
solution of~\eqref{eq:intro-lp} can be built stage by stage, by an OT problem at each node pair whose
costs are the optimal values of the same problem on the subtrees below the child pairs. Let
$V_t(i_t,j_t)$ denote the optimal value of~\eqref{eq:intro-lp} restricted to the
leaves below $i_t$ and $j_t$, with the leaf probabilities conditioned on
$i_t$ and $j_t$. Then DPP computes these values from the leaves to the roots by
the backward recursion
\begin{equation}\label{eq:intro-dpp}
V_t(i_t,j_t)=\OT\big(P(\cdot\mid i_t),Q(\cdot\mid j_t);\,V_{t+1}(i_t^+,j_t^+)\big),\qquad t=T-1,\ldots,0,
\end{equation}
where $i_t^+$ and $j_t^+$ are the sets of children of $i_t$ and $j_t$,
$P(\cdot\mid i_t)\in \R^{|i_t^+|}$ and $Q(\cdot\mid j_t)\in \R^{|j_t^+|}$ are the vectors of transition
probabilities to these children, and $V_{t+1}(i_t^+,j_t^+)$ is the matrix of
the values of the child pairs. 
At a pair of leaves, $V_T(i,j)\coleq C_{ij}$, and the optimal value
of~\eqref{eq:intro-lp} is the value at the pair of roots, see
Figure~\ref{fig:intro-trees}.

Existing methods that compute the optimal value solve every OT problem in~\eqref{eq:intro-dpp}. Pflug
and Pichler~\cite{pflug2014multistage}, Pichler and Weinhardt~\cite{pichler2022nested} and the implementations
of~\cite{eckstein2024computational,bayraktar2025fitted,mimouni2024scenario} use a
general LP solver, Qu and Tran~\cite{qu2021entropic} use the interior point solver
Tulip,
and the solver PNOT of Bontorno and Hou~\cite{bontorno2025nested} uses the
network simplex method of the Python Optimal Transport library
(POT)~\cite{POT} and processes the node pairs of a stage in parallel. These
methods solve one OT problem at each of the
$\sum_{t=0}^{T-1}|\cI_t||\cJ_t|$ node pairs, which, if every node has $\eta$ children, is proportional to the number
$mn=\eta^{2T}$ of variables of~\eqref{eq:intro-lp}. With an LP solver for every OT problem, the
largest computations of the optimal value on trees without additional structure reported in the
literature have about $10^7$ leaf pairs~\cite{bayraktar2025fitted}.

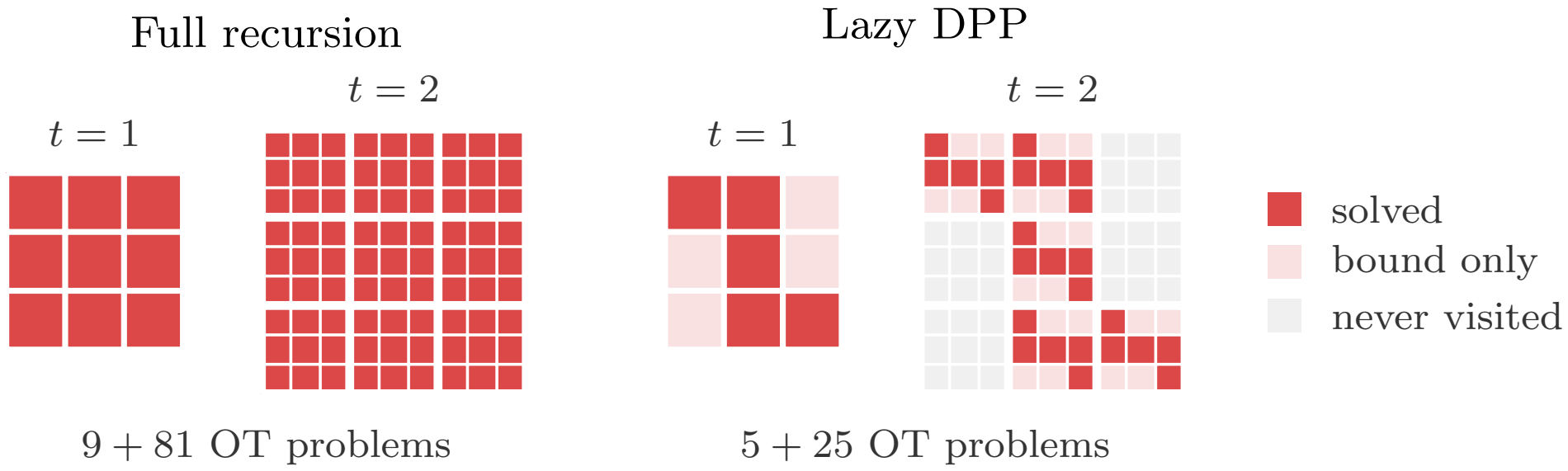
\begin{figure}[!htbp]
\centering
\adjustbox{width=0.8\linewidth}{\begin{tikzpicture}[font=\footnotesize,>=Stealth]
\colorlet{solvedC}{cHi!85}
\colorlet{boundC}{cHi!14}
\colorlet{idleC}{black!6}
\def\cs{0.42}
\def\fs{0.21}
\def\parents{1/1,1/2,2/2,3/2,3/3}
\def\kids{1/1,2/1,2/2,2/3,3/3}
\newcommand{\panel}[2]{%
\begin{scope}[shift={(#1,0)}]
  \begin{scope}[shift={(0,{(9*\fs-3*\cs)/2})}]
    \ifnum#2=0
      \fill[solvedC] (0,0) rectangle (3*\cs,3*\cs);
    \else
      \fill[boundC] (0,0) rectangle (3*\cs,3*\cs);
      \foreach \i/\j in \parents
        \fill[solvedC] ({(\j-1)*\cs},{(3-\i)*\cs}) rectangle ++(\cs,\cs);
    \fi
    \draw[white,line width=1.2pt,step=\cs] (0,0) grid (3*\cs,3*\cs);
    \node[lab,anchor=south] at (1.5*\cs,3*\cs+0.06) {$t=1$};
  \end{scope}
  \begin{scope}[shift={({3*\cs+0.56},0)}]
    \ifnum#2=0
      \fill[solvedC] (0,0) rectangle (9*\fs,9*\fs);
    \else
      \fill[idleC] (0,0) rectangle (9*\fs,9*\fs);
      \foreach \I/\J in \parents {
        \fill[boundC] ({(\J-1)*3*\fs},{(3-\I)*3*\fs}) rectangle ++(3*\fs,3*\fs);
        \foreach \i/\j in \kids
          \fill[solvedC] ({(\J-1)*3*\fs+(\j-1)*\fs},{(3-\I)*3*\fs+(3-\i)*\fs}) rectangle ++(\fs,\fs);
      }
    \fi
    \draw[white,line width=0.6pt,step=\fs] (0,0) grid (9*\fs,9*\fs);
    \draw[white,line width=1.8pt,step=3*\fs] (0,0) grid (9*\fs,9*\fs);
    \node[lab,anchor=south] at (4.5*\fs,9*\fs+0.06) {$t=2$};
  \end{scope}
\end{scope}}
\panel{0}{0}
\node[anchor=south] at ({(3*\cs+0.56+9*\fs)/2},{9*\fs+0.45}) {Full recursion};
\node[lab,anchor=north] at ({(3*\cs+0.56+9*\fs)/2},-0.12) {$9+81$ OT problems};
\panel{4.7}{1}
\node[anchor=south] at ({4.7+(3*\cs+0.56+9*\fs)/2},{9*\fs+0.45}) {Lazy DPP};
\node[lab,anchor=north] at ({4.7+(3*\cs+0.56+9*\fs)/2},-0.12) {$5+25$ OT problems};
\begin{scope}[shift={(9.0,1.2)}]
  \foreach \y/\col/\txt in {0/solvedC/{solved},
                            -0.38/boundC/{bound only},
                            -0.76/idleC/{never visited}}{
    \fill[\col] (0,\y) rectangle ++(0.24,0.24);
    \node[lab,anchor=west] at (0.32,\y+0.12) {\txt};}
\end{scope}
\end{tikzpicture}}
\caption{Node pairs at stages $1$ and $2$ of two trees with three children per node. With tight
lower bounds, the lazy DPP solves OT problems only at the pairs with positive mass.}
\label{fig:intro-lazy}
\end{figure}

In this paper, we show that most of these OT problems need not be
solved. Let $G\coleq V_{t+1}(i_t^+,j_t^+)$ be the cost matrix of an OT problem
in~\eqref{eq:intro-dpp}. An optimal vertex solution $\gamma$ of this problem has
at most $|i_t^+|+|j_t^+|-1$ positive entries, so $\inprod{G}{\gamma}$ depends only on the values of the few child
pairs in its support, and the other values are needed only to certify that $\gamma$ is optimal. Lower bounds suffice for this purpose, and we
replace $G$ by a matrix $\widehat G\leq G$, understood entrywise, whose entries are those of $G$
when they are known and lower bounds elsewhere. Let
$a\coleq P(\cdot\mid i_t)$ and $b\coleq Q(\cdot\mid j_t)$. If an optimal solution $\widehat\gamma$
of $\OT(a,b;\widehat G)$ satisfies $\widehat G_{kl}=G_{kl}$ whenever $\widehat{\gamma}_{kl}>0$, then
\begin{equation}\label{eq:intro-certificate}
\inprod{G}{\widehat\gamma}=\inprod{\widehat G}{\widehat\gamma}=\OT(a,b;\widehat G)\leq\OT(a,b;G)\leq\inprod{G}{\widehat\gamma},
\end{equation}
so $\widehat\gamma$ is also optimal for the cost matrix $G$. 
Otherwise, we compute recursively the entries of $G$ in the support of $\widehat\gamma$ that were replaced
by lower bounds, and solve
the OT problem again. The resulting certified lazy DPP computes values only at the child pairs used by the current
optimal solutions, and each child pair outside the supports keeps its lower bound, and its whole
subtree is removed from the computation, see Figure~\ref{fig:intro-lazy}.

The certificate~\eqref{eq:intro-certificate} is related to
the sparse multiscale algorithm of Schmitzer~\cite{schmitzer2016sparse},
which solves a dense OT problem by a sequence of sparse OT problems whose costs are known.
In contrast, the cost entries in~\eqref{eq:intro-dpp} are unknown optimal values further down
the trees, and a child pair outside the support prunes the entire subtree below it.

The lazy DPP is related to heuristic search methods of the AO*
type~\cite{martelli1973additive,hansen2001lao,bonet2006learning}, which also use lower bounds to expand
only the states reached by the current best solution, but differs from them in two respects. First,
these methods compare the actions at a state one by one, whereas the actions here are the vertices of
a transportation polytope, which can be exponentially many, and the lazy DPP selects the best one by
solving one OT problem. Second, the number of states expanded by these methods depends on the
heuristic and on the graph, whereas for sufficiently accurate lower bounds, the sparsity of the vertices
of transportation polytopes bounds the number of node pairs visited by the lazy DPP. Section~\ref{sec:heuristic} relates the recursion~\eqref{eq:intro-dpp} to Markov decision
processes and AND/OR graphs and compares the methods in detail.

Since the certificate~\eqref{eq:intro-certificate} uses only that the feasible set of each OT problem
does not change when its costs are replaced by lower bounds, it holds for every such OT recursion, including the multicausal problem of
Section~\ref{sec:intro-awb} and the tree mover's distance between graphs~\cite{chuang2022tree}.

\subsection{Adapted Wasserstein barycenters}\label{sec:intro-awb}
The adapted Wasserstein barycenter (AWB) of $N\geq2$ scenario
trees $X^1,\ldots,X^N$~\cite{bartl2021wasserstein,acciaio2024multicausal} with weights
$\lambda_1,\ldots,\lambda_N>0$, $\sum_k\lambda_k=1$, is a scenario tree $Y$ that solves
\begin{equation}\label{eq:intro-awb}
\min_Y\ \sum_{k=1}^N\lambda_k\AW_2(X^k,Y)^2.
\end{equation}
Since the number of nodes, the branching and the states of
$Y$ are unknown, problem~\eqref{eq:intro-awb} is posed over trees and is not an LP.
Acciaio, Kr\v{s}ek and Pammer~\cite{acciaio2024multicausal} showed that it is
equivalent to the multicausal LP problem:
\begin{equation}\label{eq:intro-mc}
\min\left\{\inprod{C}{\pi}\ \middle|\ \begin{aligned}
&\pi\geq0,\ \ \textstyle\sum_u\pi_u=1,\\
&\pi(i^1_t,\ldots,i^k,\ldots,i^N_t)=P^k(i^k\mid i^k_t)\,\pi(i^1_t,\ldots,i^N_t),\\
&\qquad 1\leq k\leq N,\ 0\leq t<T
\end{aligned}\right\}.
\end{equation}
Here $\pi$ has one entry for each tuple $u=(i^1,\ldots,i^N)$ of leaves of the $N$
trees, $\pi(i^1_t,\ldots,i^N_t)$ is the block sum below a tuple of nodes at stage
$t$ as in Section~\ref{sec:aot}, $P^k$ are the transition probabilities of $X^k$, and
$C_u\coleq\sum_{t=1}^T\sum_{k<l}\lambda_k\lambda_l\|x^k_{i^k_t}-x^l_{i^l_t}\|^2$, where
$x^k_{i^k_t}$ are the states of $X^k$. For $N=2$, \eqref{eq:intro-mc} is~\eqref{eq:intro-lp} with the cost $\lambda_1\lambda_2\sum_{t=1}^T\|x_{i_t}-y_{j_t}\|^2$. An optimal barycenter consists of the
node tuples reached by an optimal solution of~\eqref{eq:intro-mc}, with the
weighted means of their states as states. The
DPP of this LP solves a multimarginal OT problem at every node tuple, that is, at $\eta^{Nt}$ tuples at
stage $t$ if every node has $\eta$ children.

The certificate~\eqref{eq:intro-certificate} holds without change for this
LP, and we derive lower bounds on the values of node tuples from the nested
distances between pairs of the given trees. Since a vertex solution of each
multimarginal OT problem has few positive entries, the barycenter has at most
$(N\eta-N+1)^t$ of the $\eta^{Nt}$ tuples at stage $t$. With tight lower bounds, the lazy DPP solves multimarginal OT problems at few more tuples than
these, whereas the full DPP solves one at each of the $\eta^{Nt}$ tuples.

\subsection{Contributions}\label{sec:contributions}
The main contributions of this paper are as follows.
\begin{enumerate}[leftmargin=*]
\item We develop a certified lazy dynamic programming method for the adapted OT problem on
scenario trees, which we call Lazy-DPP. It solves OT problems only at the node pairs used by the
current optimal transition plans and uses lower bounds elsewhere. We also propose an efficient solver for the
small OT problems of the recursion, which combines closed-form solutions of special cases, a support
identification by a few iterations of the Bregman ADMM for OT~\cite{hou2026otbadmm}, and a
transportation simplex method with warm restarts.

\item We prove that Lazy-DPP terminates with the optimal value and an
optimal solution for any valid lower bounds. This also holds for the general OT recursions of
Section~\ref{sec:nested}. For
adapted OT, we derive lower
bounds on the values $V_t(i_t,j_t)$ of node pairs from the stagewise marginals of the two subtrees, which
equal these values when one subtree consists of a single path and are consistent
with the recursion, so that the computed values and lower bounds certify the optimal value.

\item We show that Lazy-DPP visits only child pairs in the supports of
transition plans whose costs exceed the optimal ones by at most the largest error $\varepsilon$ of the lower
bounds.
When $\varepsilon$ is sufficiently small, we prove that
Lazy-DPP solves at most two OT problems at each node pair with positive mass in an
optimal solution and none at the other node pairs. Hence it visits at most $(2\eta-1)^t$ node pairs at stage $t$ if every
node has $\eta\geq2$ children, whereas the full recursion solves OT problems at all $\eta^{2t}$ node
pairs.

\item We extend the method to the multicausal transport problem of
Section~\ref{sec:intro-awb} and apply it to the adapted Wasserstein barycenter. We
derive lower bounds on the values of node tuples from the nested distances
between pairs of the given trees, and bound the number of tuples reached by
the optimal solutions, which equals the size of the barycenter tree. We also apply Lazy-DPP to
scenario tree reduction, which reuses the values and lower bounds of unchanged node pairs.

\item We conduct extensive numerical experiments on adapted OT problems from the literature and on
larger instances generated in the same way, as well as on adapted barycenters and scenario tree
reduction. Lazy-DPP is faster than the methods of the original papers by more than $9000$ times on
some instances, and faster than the full recursion with the same solver (Full-DPP) by more than $460$
times on some instances. On trees built from $3\times10^6$ paths of a fake Brownian motion, it solves OT
problems with at least two rows and two columns at about $5.9\times10^3$ node pairs instead of
$7.1\times10^9$, and it computes adapted barycenters with about $1.1\times10^9$ leaves of four trees
within three minutes.
\end{enumerate}

\subsection{Organization}\label{sec:organization}
Section~\ref{sec:setting} states the problem and its DPP, Section~\ref{sec:lazy} develops and analyzes the
certified lazy DPP, Section~\ref{sec:impl} gives its lower bounds and OT solver, Section~\ref{sec:ext} treats
general OT recursions, path costs that are not stage-additive, adapted barycenters and scenario tree
reduction, and Section~\ref{sec:numerical} reports numerical experiments. The test problems are described in
Appendix~\ref{app:tests}.

\subsection{Notation}\label{sec:notation}
We use the following notation throughout the paper. 
\begin{itemize}[leftmargin=0pt,itemsep=5pt,topsep=5pt]
\item[] \tb{Vectors and matrices}:
For a finite set $S$, we index the entries of a vector in $\R^{|S|}$ by the
elements of $S$, and similarly for the rows and columns of matrices. We use $e$ to denote the all-ones vector of the appropriate dimension. For
matrices of the same size, $\inprod{A}{B}\coleq\sum_{i,j}A_{ij}B_{ij}$, and the
inequality $A\leq B$ is understood entrywise. For a nonnegative matrix
$\gamma$, $\operatorname{supp}\gamma\coleq\{(i,j)\mid\gamma_{ij}>0\}$.

\item[] \tb{Scenario trees} (Section~\ref{sec:aot}):
The two trees have node sets $\cI_t$ and $\cJ_t$ at the stages $t=0,\ldots,T$,
with roots $i_0$ and $j_0$. The symbols $i_t$ and $j_t$ denote nodes at stage $t$,
and $i$ and $j$ denote leaves. For a leaf $i$, $i_t$ also denotes its ancestor
at stage $t$, and $i\succ i_t$ means that $i$ lies below $i_t$. The set of children of
$i_t$ is $i_t^+$, the transition probabilities are $P(i'\mid i_t)$, $i'\in i_t^+$, and
the states are $x_{i_t}\in\R^d$. The data of the second tree are $j_t^+$,
$Q(j'\mid j_t)$ and $y_{j_t}\in\R^d$. The leaf probabilities are $p\in\R^{m}$ and
$q\in\R^{n}$. For a matrix $\pi\in\R^{m\times n}$ and nodes $i_t$ and $j_t$, the block sum
is $\pi(i_t,j_t)\coleq\sum_{i\succ i_t,\,j\succ j_t}\pi_{ij}$. These objects are defined in
Sections~\ref{sec:trees} and~\ref{sec:lp}.

\item[] \tb{Norms and Gaussian distributions}:
We use $\|\cdot\|$ for the Euclidean norm and $\|\cdot\|_1$ for the sum of the
absolute values of the entries. For a matrix $K$, $\|K\|_F$ is its Frobenius norm
and $\operatorname{diag}(K)$ the vector of its diagonal entries, and
$N(\bar x,\Sigma)$ denotes the normal distribution with mean $\bar x$ and
covariance matrix $\Sigma$.
An empty product is $1$.

\item[] \tb{Optimal transport} (Section~\ref{sec:framework}):
For $a\in\R^k_{+}$ and $b\in\R^l_{+}$ with $e^\top a=e^\top b=1$, the transport polytope is
$\Pi(a,b)\coleq\{\gamma\in\R^{k\times l}\mid\gamma e=a,\ \gamma^\top e=b,\ \gamma\geq0\}$. For a cost
matrix $G\in\R^{k\times l}$, $\OT(a,b;G)\coleq\min\{\inprod{G}{\gamma}\mid\gamma\in\Pi(a,b)\}$ denotes
the optimal value of the OT problem.
\end{itemize}

\section{Problem setting}\label{sec:setting}

We first define scenario
trees and the cost of a pair of paths, and formulate the adapted OT problem as an LP whose
variables are indexed by the pairs of leaves of the two trees. We next
reformulate it over transition plans, which decouples the constraints across pairs of
nodes at the same stage, and state its dynamic programming principle (DPP),
which reduces the LP problem to a sequence of smaller OT problems.

\subsection{Scenario trees}\label{sec:trees}
A scenario tree represents a discrete-time stochastic process with $T$ stages, states in
$\R^d$ and finitely many paths. Its nodes at stage $t$ are the possible histories
$(x_1,\ldots,x_t)$, and its transition probabilities are the conditional probabilities of the
one-step extensions of a history, whose product along a path is the probability of the path. We use
the following definition.

\begin{definition}[Scenario tree]\label{def:tree}
A scenario tree with $T\geq1$ stages consists of the following data.
\textup{(a)}~Finite and pairwise disjoint node sets $\cI_0,\ldots,\cI_T$,
where $\cI_0=\{i_0\}$ consists of the root $i_0$. The nodes in $\cI_T$ are
called leaves. \textup{(b)}~For every $0\leq t<T$ and every node $i_t\in\cI_t$, a nonempty
set of children $i_t^+\subseteq\cI_{t+1}$, such that the sets $i_t^+$,
$i_t\in\cI_t$, form a partition of $\cI_{t+1}$. \textup{(c)}~For every $0\leq t<T$ and every node $i_t\in\cI_t$, transition
probabilities $P(i'\mid i_t)>0$, $i'\in i_t^+$, with
$\sum_{i'\in i_t^+}P(i'\mid i_t)=1$. \textup{(d)}~For every $1\leq t\leq T$ and every node $i_t\in\cI_t$, a state
$x_{i_t}\in\R^d$.
\end{definition}

We use $\cI_t$ and $\cJ_t$ for the two trees, so that the letters $i$ and $j$ of their nodes indicate the tree.
By Definition~\ref{def:tree}(b), every node $i_s\in\cI_s$ has a unique
sequence of ancestors $(i_0,i_1,\ldots,i_s)$ with $i_t\in\cI_t$ and $i_{t+1}\in i_t^+$
for $0\leq t<s$. The symbol $i_t$ denotes a generic
node in $\cI_t$ and, when a node $i_s$ with $s\geq t$ is given, the ancestor of
$i_s$ at stage $t$, and we write $i_s\succ i_t$ or $i_t\prec i_s$, so that $i_s\succ i_s$. A leaf is
written as $i=i_T\in\cI_T$, and it represents the path $(x_{i_1},\ldots,x_{i_T})$.

The probability of moving from a node $i_t$ to a node $i_s\succ i_t$ is the
product of the transition probabilities along the path between them, $P(i_s\mid i_t)\coleq\prod_{u=t}^{s-1}P(i_{u+1}\mid i_u)$ for $0\leq t<s\leq T$,
and $P(i_t\mid i_t)\coleq1$; for a leaf $i=i_T$, this gives $P(i\mid i_t)$. The probability of the leaf $i$ is
$p_i\coleq P(i\mid i_0)$. Using Definition~\ref{def:tree}(c) at the stages
$t,\ldots,T-1$, we can readily verify that $\sum_{i\succ i_t}P(i\mid i_t)=1$
for every node $i_t\in\cI_t$. In particular, $p$ is a probability vector on $\cI_T$. Thus the paths
$(x_{i_1},\ldots,x_{i_T})$, $i=i_T\in\cI_T$, with the probabilities $p_i$ describe a
stochastic process with finitely many paths. If different children of
every node have different states, then $P(i'\mid i_t)$, $i'\in i_t^+$, is the
conditional probability that the next state is $x_{i'}$, given the history
$(x_{i_1},\ldots,x_{i_t})$.
The second scenario tree has the same number $T$ of stages, and its data
are denoted as follows: node sets $\cJ_t$ with root $j_0$, generic
nodes $j_t\in\cJ_t$, children $j_t^+$, transition probabilities
$Q(j'\mid j_t)$, states $y_{j_t}\in\R^d$, leaves $j\in\cJ_T$, the
relation $j\succ j_t$, the probabilities $Q(j\mid j_t)$ and the leaf
probabilities $q_j\coleq Q(j\mid j_0)$.

For a given order $r\geq1$, the cost of the leaf pair $(i,j)$ is the sum
of the distances between the two paths 
$(i_1,\ldots,i_T)$ and 
$(j_1,\ldots,j_T)$
at the stages $1,\ldots,T$,
\begin{equation}\label{eq:cost}
C_{ij}\coleq\sum_{t=1}^T\|x_{i_t}-y_{j_t}\|^r,\qquad i=i_T\in\cI_T,\ {j=j_T}\in\cJ_T,
\end{equation}
and $C\in\R^{m\times n}$ denotes the cost matrix with entries
$C_{ij}$. The results of this section hold for an arbitrary cost matrix
in place of $C$.

\subsection{The adapted OT problem}\label{sec:lp}
The adapted OT problem couples the leaves of the two trees, as OT between
$p$ and $q$ does, but additionally requires the coupling to respect the
order in which the two paths are revealed. For later reference, we label
the two groups of constraints in~\eqref{eq:intro-lp} as
\begin{align}
\pi(i,j_t)&=P(i\mid i_t)\,\pi(i_t,j_t),& i_t\prec i\in\cI_T,\ j_t\in\cJ_t,\ 0\leq t<T,\label{eq:C1}\\
\pi(i_t,j)&=Q(j\mid j_t)\,\pi(i_t,j_t),& j_t\prec j\in\cJ_T,\ i_t\in\cI_t,\ 0\leq t<T.\label{eq:C2}
\end{align}

To explain~\eqref{eq:C1}, fix a node pair $(i_t,j_t)$ with $\pi(i_t,j_t)>0$,
and let $\pi(i,j\mid i_t,j_t)\coleq\pi_{ij}/\pi(i_t,j_t)$, $i\succ i_t$, $j\succ j_t$,
denote the conditional probability of the leaf pair $(i,j)$ given the
node pair $(i_t,j_t)$. Dividing~\eqref{eq:C1} by $\pi(i_t,j_t)$ gives $\sum_{j\succ j_t}\pi(i,j\mid i_t,j_t)=P(i\mid i_t)$ for $i_t\prec i\in \cI_T$.
Thus, given the current
node pair $(i_t,j_t)$, the first path reaches the leaf $i$ with its own
conditional probability $P(i\mid i_t)$, whatever the node $j_t$ of the
second path is. Constraint~\eqref{eq:C2} states the same with the two
trees exchanged. If $\pi(i_t,j_t)=0$ and $\pi\geq0$, then both sides
of~\eqref{eq:C1} and of~\eqref{eq:C2} vanish, since
$0\leq\pi(i,j_t)\leq\pi(i_t,j_t)$ and $0\leq\pi(i_t,j)\leq\pi(i_t,j_t)$.
Since every feasible point of~\eqref{eq:intro-lp} is a coupling of $p$ and $q$, the
optimal value of~\eqref{eq:intro-lp} is at least the OT value between $p$ and $q$.
A variant of the example in~\cite[Section~1 and Figure~1]{backhoff2022estimating} shows that this gap does not vanish even when the OT value tends
to zero.

\subsection{Reformulation by transition plans}\label{sec:kernel}
\begin{figure}[!htbp]
\centering
\adjustbox{width=0.9\linewidth}{\begin{tikzpicture}[font=\footnotesize,>=Stealth]
\def\cs{0.32}
\gridbg{0}{0}{10}{8}{\cs}
\fill[cHi!30] (2*\cs,2*\cs) rectangle (8*\cs,6*\cs);
\gridfg{0}{0}{10}{8}{\cs}
\draw[white,line width=2.4pt] (2*\cs,0)--(2*\cs,8*\cs) (8*\cs,0)--(8*\cs,8*\cs)
                              (0,2*\cs)--(10*\cs,2*\cs) (0,6*\cs)--(10*\cs,6*\cs);
\draw[white,line width=1.8pt] (4*\cs,2*\cs)--(4*\cs,6*\cs) (6*\cs,2*\cs)--(6*\cs,6*\cs)
                              (2*\cs,4*\cs)--(8*\cs,4*\cs);
\draw[cMu,line width=0.6pt,decorate,decoration={brace,amplitude=3pt}]
  (-0.12,2*\cs+0.03)--(-0.12,6*\cs-0.03) node[midway,left=3pt,font=\scriptsize,text=cMu] {$i_t$};
\draw[cNu,line width=0.6pt,decorate,decoration={brace,amplitude=3pt}]
  (2*\cs+0.03,8*\cs+0.12)--(8*\cs-0.03,8*\cs+0.12) node[midway,above=3pt,font=\scriptsize,text=cNu] {$j_t$};
\node[anchor=north] at (5*\cs,-0.15) {$\pi=(\pi_{ij})$};
\def\bs{0.5}
\begin{scope}[shift={(10*\cs+3.7,4*\cs-\bs)}]
  \fill[cHi!30] (0,0) rectangle (3*\bs,2*\bs);
  \draw[white,line width=1.2pt,step=\bs] (0,0) grid (3*\bs,2*\bs);
  \draw[cMu,line width=0.6pt,decorate,decoration={brace,amplitude=3pt}]
    (-0.12,0.03)--(-0.12,2*\bs-0.03) node[midway,left=3pt,font=\scriptsize,text=cMu] {$i_t^+$};
  \draw[cNu,line width=0.6pt,decorate,decoration={brace,amplitude=3pt}]
    (0.03,2*\bs+0.12)--(3*\bs-0.03,2*\bs+0.12) node[midway,above=3pt,font=\scriptsize,text=cNu] {$j_t^+$};
  \node[anchor=north] at (1.5*\bs,-0.15) {$\pi_{t+1}(\cdot,\cdot\mid i_t,j_t)$};
  \draw[arr] (3*\bs+0.1,\bs)--++(0.35,0) node[lab,right,align=left]
    {row sums $P(\cdot\mid i_t)$\\column sums $Q(\cdot\mid j_t)$};
  \coordinate (Bw) at (-0.85,\bs);
\end{scope}
\draw[arr] (10*\cs+0.15,4*\cs)--node[lab,above]{child-block sums}node[lab,below]{divided by $\pi(i_t,j_t)$}(Bw);
\end{tikzpicture}}
\caption{The leaf-pair matrix $\pi$ grouped by nodes. The subblock sums of the red block, divided by $\pi(i_t,j_t)$, give $\pi_{t+1}(\cdot,\cdot\mid i_t,j_t)$.}
\label{fig:block}
\end{figure}
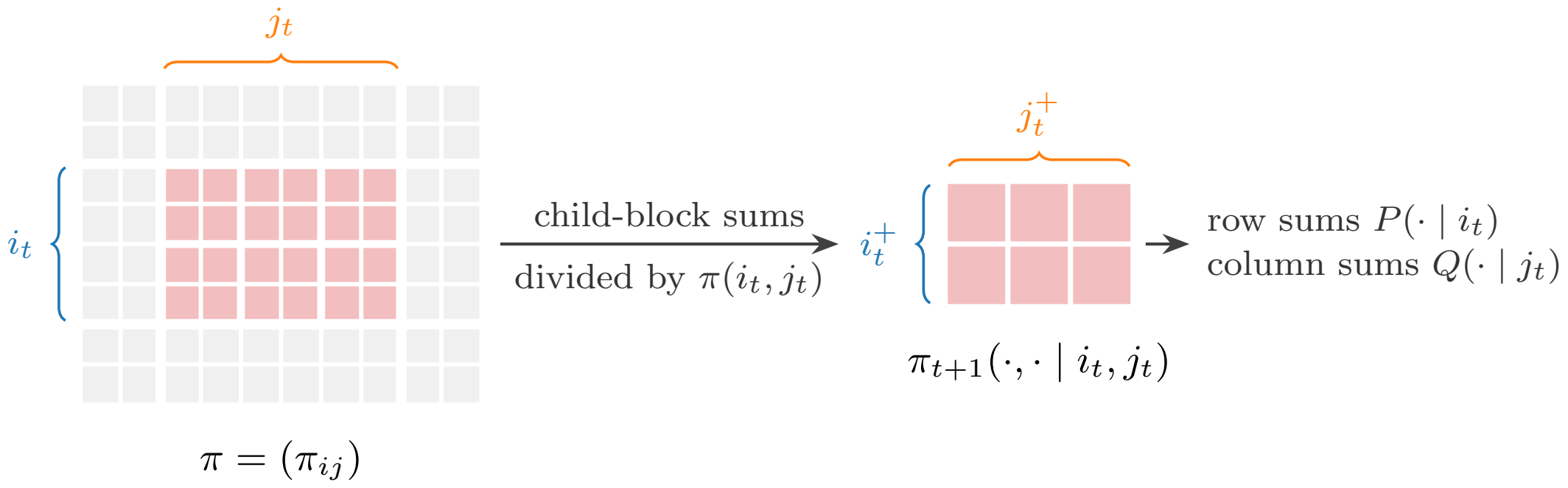

The constraints~\eqref{eq:C1}--\eqref{eq:C2} couple all leaf pairs below a
node pair. We show that they decouple into one
transport constraint for each node pair, once the coupling is described
by its conditional probabilities of the child pairs, see
Figure~\ref{fig:block}. This reformulation leads to the DPP in Section~\ref{sec:dpp}.

For every $0\leq t<T$ and every node pair $(i_t,j_t)\in\cI_t\times\cJ_t$, let
$\pi_{t+1}(\cdot,\cdot\mid i_t,j_t)\in\R^{|i_t^+|\times|j_t^+|}$ be a matrix whose entry
$\pi_{t+1}(i',j'\mid i_t,j_t)$ is the probability of moving to the child pair
$(i',j')$ from the node pair $(i_t,j_t)$; we call it the transition plan at $(i_t,j_t)$. We consider the following problem:
\begin{equation}\label{eq:kernel}
\begin{array}{cl}
\displaystyle\min_{\pi_1,\ldots,\pi_T} & \displaystyle\sum_{i\in\cI_T,\,j\in\cJ_T}\pi_1(i_1,j_1\mid i_0,j_0)\,\pi_2(i_2,j_2\mid i_1,j_1)\cdots\pi_T(i,j\mid i_{T-1},j_{T-1})\,C_{ij}\\[12pt]
\text{s.t.} & \pi_{t+1}(\cdot,\cdot\mid i_t,j_t)\in\Pi\big(P(\cdot\mid i_t),Q(\cdot\mid j_t)\big),\qquad
(i_t,j_t)\in\cI_t\times\cJ_t,\ 0\leq t<T,
\end{array}
\end{equation}
where $P(\cdot\mid i_t)\in\R^{|i_t^+|}$ and $Q(\cdot\mid j_t)\in\R^{|j_t^+|}$ are the
vectors of transition probabilities, and $(i_0,\ldots,i_T)$ and
$(j_0,\ldots,j_T)$ are the ancestors of 
$i:=i_T$ and $j:=j_T$. Each constraint
in~\eqref{eq:kernel} is the constraint of an OT problem between the
transition probabilities of $i_t$ and that of $j_t$. The objective function
of~\eqref{eq:kernel} is $\inprod{C}{\pi}$ for the product matrix
\begin{equation}\label{eq:product}
\pi_{ij}\coleq\prod_{t=0}^{T-1}\pi_{t+1}(i_{t+1},j_{t+1}\mid i_t,j_t),\qquad i\in\cI_T,\ j\in\cJ_T.
\end{equation}
The following proposition shows that~\eqref{eq:product} maps the
feasible set of~\eqref{eq:kernel} onto the feasible set
of~\eqref{eq:intro-lp}.
It is the representation of bicausal
couplings by transition plans~\cite[Proposition~5.1]{backhoff2017causal} for scenario trees. 

\begin{proposition}[Reformulation by transition plans]\label{prop:equiv}
\textup{(i)} If $\pi_1,\ldots,\pi_T$ are feasible for~\eqref{eq:kernel}, then
the matrix $\pi$ in~\eqref{eq:product} is feasible for~\eqref{eq:intro-lp}.
\textup{(ii)} Conversely, let $\pi$ be feasible for~\eqref{eq:intro-lp}. For
$0\leq t<T$ and $(i_t,j_t)\in\cI_t\times\cJ_t$, define
\begin{equation*}
\pi_{t+1}(i',j'\mid i_t,j_t)\coleq
\begin{cases}\pi(i',j')/\pi(i_t,j_t) & \text{if}\ \pi(i_t,j_t)>0,\\
P(i'\mid i_t)\,Q(j'\mid j_t) & \text{if}\ \pi(i_t,j_t)=0,\end{cases}
\qquad i'\in i_t^+,\ j'\in j_t^+.
\end{equation*}
Then $\pi_1,\ldots,\pi_T$ are feasible for~\eqref{eq:kernel}, and their
product~\eqref{eq:product} is $\pi$.

\textup{(iii)} Problems~\eqref{eq:intro-lp} and~\eqref{eq:kernel} have the same
optimal value.
\end{proposition}
For the
product~\eqref{eq:product}, summing over the children from $t=T$ backward and using
that each transition plan has total mass one gives the block sums
\begin{equation}\label{eq:blockprod}
\pi(i_t,j_t)=\prod_{s=0}^{t-1}\pi_{s+1}(i_{s+1},j_{s+1}\mid i_s,j_s),\qquad(i_t,j_t)\in\cI_t\times\cJ_t,\ 0\leq t\leq T.
\end{equation}

\subsection{Dynamic programming principle}\label{sec:dpp}
In the objective function of~\eqref{eq:kernel}, the matrices of the last
stage $\pi_T(\cdot,\cdot\mid i_{T-1},j_{T-1})$ appear in separate sums, one for each
node pair $(i_{T-1},j_{T-1})$. Hence they can be optimized independently, and
proceeding backward in this way gives the recursion~\eqref{eq:intro-dpp} for
$t=T-1,\ldots,0$, starting from $V_T(i,j)\coleq C_{ij}$ for $i\in\cI_T$ and $j\in\cJ_T$,
where the entries of the matrix $V_{t+1}(i_t^+,j_t^+)\in\R^{|i_t^+|\times|j_t^+|}$  are the values of the child
pairs of $(i_t,j_t)$, see Figure~\ref{fig:intro-trees}.

\begin{proposition}[Dynamic programming principle]\label{prop:dpp}
\textup{(i)} The optimal values of~\eqref{eq:kernel} and~\eqref{eq:intro-lp} are equal to
$V_0(i_0,j_0)$.

\textup{(ii)} If, for every $0\leq t<T$ and every node pair
$(i_t,j_t)\in\cI_t\times\cJ_t$, the matrix $\pi_{t+1}(\cdot,\cdot\mid i_t,j_t)$ is an
optimal solution of the OT problem in~\eqref{eq:intro-dpp}, then
$\pi_1,\ldots,\pi_T$ form an optimal solution of~\eqref{eq:kernel}, and their
product~\eqref{eq:product} is an optimal solution of~\eqref{eq:intro-lp}.
\end{proposition}
Proposition~\ref{prop:dpp} is the dynamic programming principle of
bicausal transport~\cite[Proposition~5.2]{backhoff2017causal}, which holds for an
arbitrary cost matrix $C$.

By Proposition~\ref{prop:dpp}, solving~\eqref{eq:intro-lp} amounts to solving
the OT problems in~\eqref{eq:intro-dpp}, one for each node pair
$(i_t,j_t)\in\cI_t\times\cJ_t$ and each $0\leq t<T$. Hence the recursion solves
$\sum_{t=0}^{T-1}|\cI_t||\cJ_t|$ OT problems, and the one at $(i_t,j_t)$ has size $|i_t^+|\times|j_t^+|$. The
OT problems at the same stage are independent of each other and can be
solved in parallel. If every node of both trees with $t<T$ has $\eta\geq2$
children, then this is the number $(\eta^{2T}-1)/(\eta^2-1)$, and these OT problems have size $\eta\times\eta$.

\section{Certified lazy dynamic programming}\label{sec:lazy}
The recursion~\eqref{eq:intro-dpp} solves an OT problem at every node pair.
However, an optimal solution of~\eqref{eq:intro-lp} has positive mass at only a few
node pairs. Indeed, every OT problem in~\eqref{eq:intro-dpp} has an optimal vertex
solution with at most $|i_t^+|+|j_t^+|-1$ positive
entries
\cite[Theorem 8.1.2]{Brualdi2006}.
If every node has $\eta$ children
and every $\pi_{t+1}(\cdot,\cdot\mid i_t,j_t)$ in Proposition~\ref{prop:dpp}(ii) is such a vertex
solution, then, by~\eqref{eq:blockprod}, each node pair with positive mass has at most
$2\eta-1$ child pairs with positive mass, and hence at most $(2\eta-1)^t$ of the $\eta^{2t}$
node pairs at stage $t$ have positive mass. Since the objective value $\inprod{G}{\gamma}$ of
an OT problem depends only on the entries of $G$ in the support of $\gamma$, the values of
the other child pairs are needed only to certify that $\gamma$ is optimal, and lower
bounds suffice for this purpose by~\eqref{eq:intro-certificate}. The lazy DPP is based on
this crucial observation: it computes the values of child pairs only when they are in the support of
the current optimal solutions and uses lower bounds at all other child pairs.

We first separate the costs of the past stages from the values
(Section~\ref{sec:future}), then state the certificate and the algorithm
(Section~\ref{sec:algorithm}), bound the number of OT problems solved
(Section~\ref{sec:work}) and compare it with heuristic search (Section~\ref{sec:heuristic}). Section~\ref{sec:impl} constructs computable lower bounds, solves
the OT problems and describes the implementation. In Sections~\ref{sec:lazy}
and~\ref{sec:impl}, the cost is stage-additive, i.e.,
\begin{equation}\label{eq:stagecost}
C_{ij}=\sum_{t=1}^Tc(x_{i_t},y_{j_t}),\qquad i\in\cI_T,\ j\in\cJ_T,
\end{equation}
for a function $c:\R^d\times\R^d\to\R$, and~\eqref{eq:cost} is the case
$c(x,y)=\|x-y\|^r$. For a node $i_t$ and $t\leq s\leq T$, we use the set of its descendants
at stage $s$ and their probabilities,
\begin{equation}\label{eq:stage-marginal}
\cI_s(i_t)\coleq\{i_s\in\cI_s\mid i_s\succ i_t\},\qquad
P_s(\cdot\mid i_t)\coleq\big(P(i_s\mid i_t)\big)_{i_s\in\cI_s(i_t)},
\end{equation}
where $P_s(\cdot\mid i_t)$ is a probability vector, the stage-$s$ marginal of the subtree
below $i_t$; for $s=t+1$, it is the vector $P(\cdot\mid i_t)$ of transition probabilities. The sets $\cJ_s(j_t)$ and the vectors $Q_s(\cdot\mid j_t)$ are defined in the
same way for the second tree.

\subsection{Future values}\label{sec:future}
Every leaf pair below a node pair $(i_t,j_t)$ has paths that pass through the
ancestors of $i_t$ and $j_t$, so all these leaf pairs have the same costs
$c(x_{i_s},y_{j_s})$ of the stages $s\leq t$. Hence $V_t(i_t,j_t)$ is the sum of these costs
and the optimal expected cost of the stages $t+1,\ldots,T$. We separate the latter and
define the future value
\begin{equation}\label{eq:future}
F_t(i_t,j_t)\coleq V_t(i_t,j_t)-\sum_{s=1}^tc(x_{i_s},y_{j_s}),\qquad(i_t,j_t)\in\cI_t\times\cJ_t,\ 0\leq t\leq T,
\end{equation}
so that $F_T=0$ and $F_0(i_0,j_0)=V_0(i_0,j_0)$. The lazy DPP needs lower bounds only
on these future values. A simple lower bound couples the two subtrees separately at each
stage and thus ignores the links between the stages. For $0\leq t<s\leq T$, we define
the stagewise OT values
\begin{equation} \label{eq:ws}
w_s(i_t,j_t)\coleq\OT\big(P_s(\cdot\mid i_t),Q_s(\cdot\mid j_t);\,G^s\big),
\end{equation}
where $G^s_{i_sj_s}\coleq c(x_{i_s},y_{j_s})$ for $i_s\in\cI_s(i_t)$ and $j_s\in\cJ_s(j_t)$.
The following proposition gives the recursion for $F_t$ and shows that
the sum of the stagewise OT values is a lower bound on $F_t$, which equals $F_t$ when one
of the two subtrees is a single path.

\begin{proposition}[Future values]\label{prop:future}
Suppose that the cost is given by~\eqref{eq:stagecost}, and let
$0\leq t<T$ and $(i_t,j_t)\in\cI_t\times\cJ_t$.
\textup{(i)}~(Recursion.) Define the matrix $G\in\R^{|i_t^+|\times|j_t^+|}$ by
$G_{i'j'}\coleq c(x_{i'},y_{j'})+F_{t+1}(i',j')$. Then
\begin{eqnarray}\label{eq:future-dpp}
F_t(i_t,j_t)=\OT\big(P(\cdot\mid i_t),Q(\cdot\mid j_t);\,G\big),
\end{eqnarray}
and the OT problems in~\eqref{eq:intro-dpp} and~\eqref{eq:future-dpp} have the same
optimal solutions. Hence $F_t(i_t,j_t)$ depends only on the states and
transition probabilities of the descendants of $i_t$ and $j_t$. \textup{(ii)}~(Lower bound.) $F_t(i_t,j_t)\geq\sum_{s=t+1}^Tw_s(i_t,j_t)$. \textup{(iii)}~(Single path.) If every node $j_s\in\cJ_s(j_t)$ with $t\leq s<T$ has
exactly one child, then $\cJ_s(j_t)=\{j_s\}$ for $t<s\leq T$, and
\begin{equation}\label{eq:chain}
F_t(i_t,j_t)=\sum_{s=t+1}^Tw_s(i_t,j_t)=\sum_{s=t+1}^T\ \sum_{i_s\in\cI_s(i_t)}P(i_s\mid i_t)\,c(x_{i_s},y_{j_s}).
\end{equation}
\vskip-1.6mm
\noindent 
The same holds with the two trees exchanged.
\end{proposition}
\beginproof
\textup{(i)} By the definition in~\eqref{eq:future}, $V_{t+1}(i',j')=\sum_{s=1}^tc(x_{i_s},y_{j_s})+G_{i'j'}$ for $i'\in i_t^+$ and $j'\in j_t^+$,
where the first sum does not depend on $(i',j')$. Since
$\inprod{ee^\top}{\gamma}=1$ for every $\gamma\in\Pi(P(\cdot\mid i_t),Q(\cdot\mid j_t))$,
the objective functions of the OT problems in~\eqref{eq:intro-dpp}
and~\eqref{eq:future-dpp} differ by this constant on the common feasible
set. Hence they have the same optimal solutions, and subtracting the
constant from~\eqref{eq:intro-dpp} gives~\eqref{eq:future-dpp}. Since $F_T=0$,
backward induction on $t$ using~\eqref{eq:future-dpp} shows that
$F_t(i_t,j_t)$ depends only on the states and transition probabilities
of the descendants of $i_t$ and $j_t$.

\textup{(ii)} For $t\leq u<T$ and every node pair $(i_u,j_u)$ with
$i_u\in\cI_u(i_t)$ and $j_u\in\cJ_u(j_t)$, let $\pi_{u+1}(\cdot,\cdot\mid i_u,j_u)$
be an optimal solution of the OT problem in~\eqref{eq:intro-dpp}. For $t\leq s\leq T$,
define $\kappa(i_s,j_s)\coleq\prod_{u=t}^{s-1}\pi_{u+1}(i_{u+1},j_{u+1}\mid i_u,j_u)$ for $i_s\in\cI_s(i_t)$ and $j_s\in\cJ_s(j_t)$.
We first show that the matrix
$(\kappa(i_s,j_s))$ belongs to $\Pi(P_s(\cdot\mid i_t),Q_s(\cdot\mid j_t))$, where $P_s(\cdot\mid i_t)$ is defined in \eqref{eq:stage-marginal}.
Obviously the matrix is nonnegative. For $s=t$, its only entry is $\kappa(i_t,j_t)=1$. 
We prove that the row sums of $(\kappa(i_s,j_s))$
are equal to $P_s(\cdot\mid i_t)$ by induction.
Suppose its row
sums at stage $s$ are $P(i_s\mid i_t)$ for $i_s\in \cI_s(i_t)$. Then, by the row sums of
$\pi_{s+1}(\cdot,\cdot\mid i_s,j_s)$, we get for any $i_{s+1}\in \cI_{s+1}(i_t)$,
\begin{equation*}
\begin{aligned}
\sum_{j_{s+1}\in\cJ_{s+1}(j_t)}\kappa(i_{s+1},j_{s+1})
&=\sum_{j_s\in\cJ_s(j_t)}\kappa(i_s,j_s)\sum_{j'\in j_s^+}\pi_{s+1}(i_{s+1},j'\mid i_s,j_s)\\
&=P(i_s\mid i_t)\,P(i_{s+1}\mid i_s),
\end{aligned}
\end{equation*}
which is $P(i_{s+1}\mid i_t)$, and this completes
the induction step at stage $s+1$.
The column sums are obtained in the same way.

Next, as for~\eqref{eq:blockprod}, the sums of the transition plans
over the children are one, so
$\kappa(i_s,j_s)=\sum_{i\succ i_s,\,j\succ j_s}\kappa(i,j)$ for $t\leq s\leq T$.
Since all transition plans are optimal, Proposition~\ref{prop:dpp}(ii)
applied to the subtrees below $i_t$ and $j_t$ gives $V_t(i_t,j_t)=\sum_{i\succ i_t,\,j\succ j_t}\kappa(i,j)\,C_{ij}$.
Substituting~\eqref{eq:stagecost},
and using that the ancestors at the stages $s\leq t$ are $i_s$ and $j_s$ for
all leaves below $(i_t,j_t)$, we get
\begin{equation*}
\begin{aligned}
V_t(i_t,j_t)&=\sum_{s=1}^tc(x_{i_s},y_{j_s})
+\sum_{s=t+1}^T\ \sum_{i_s\in\cI_s(i_t),\,j_s\in\cJ_s(j_t)}\kappa(i_s,j_s)\,c(x_{i_s},y_{j_s})\\
&\geq\sum_{s=1}^tc(x_{i_s},y_{j_s})+\sum_{s=t+1}^Tw_s(i_t,j_t),
\end{aligned}
\end{equation*}
where the last inequality uses
the optimality of $w_s(i_t,j_t)$.
Subtracting the first sum gives~\textup{(ii)}.

\textup{(iii)} Since every node $j_s\in\cJ_s(j_t)$ with $s<T$ has one child,
$\cJ_s(j_t)$ has one element for $t<s\leq T$, and $Q_s(\cdot\mid j_t)=1$.
The set $\Pi(a,1)$ contains only the vector $a$. Hence each transition plan
below $(i_t,j_t)$ is uniquely determined, $\kappa(i_s,j_s)=P(i_s\mid i_t)$, and the
inequality in the proof of~\textup{(ii)} holds with equality. This
gives~\eqref{eq:chain}.
\endproof

The recursion~\eqref{eq:future-dpp} is the DPP~\eqref{eq:intro-dpp} after the constant
past costs are subtracted, so both have the same optimal transition plans. Unlike $V_t$,
however, $F_t$ does not depend on the states of the ancestors of $i_t$ and $j_t$, but only
on the two subtrees below them. Hence node pairs whose subtrees have the same transition probabilities and states 
have the same
future value, which we use in Sections~\ref{sec:numerical} and~\ref{sec:app-reduction},
and lower bounds on $F_t$ can be computed from the subtrees alone
(Section~\ref{sec:bounds}).

\subsection{Algorithm and certificate}\label{sec:algorithm}
The following lemma is the basis of the algorithm. It shows that an OT
problem whose cost matrix is replaced by a lower bound has the same optimal value as
soon as its optimal solution uses only entries at which the bound is attained.

\begin{lemma}[Lower-bound certificate]\label{lem:certificate}
Let $a$ and $b$ be probability vectors, and let $\widehat G\leq G$ be cost matrices
of the same size, with the inequality understood entrywise. Let $\widehat\gamma$ be
an optimal solution of the OT problem $\OT(a,b;\widehat G)$ with
$\widehat G_{ij}=G_{ij}$ for all $(i,j)\in\operatorname{supp}\widehat\gamma$. Then $\widehat\gamma$ is an optimal solution of
$\OT(a,b;G)$, and $\OT(a,b;G)=\inprod{\widehat G}{\widehat\gamma}$.
\end{lemma}
\beginproof
This is the chain~\eqref{eq:intro-certificate}, whose first inequality holds because
$\inprod{\widehat G}{\gamma'}\leq\inprod{G}{\gamma'}$ for every $\gamma'\geq0$.
\endproof

Lemma~\ref{lem:certificate} suggests computing~\eqref{eq:future-dpp} at a node pair
$(i_t,j_t)$ as follows: solve the OT problem with lower bounds in place of the unknown future
values of the child pairs, compute the future values only 
for the child pairs in the support of the
optimal solution, and repeat until the certificate of Lemma~\ref{lem:certificate}
holds. Let $A$ denote the set of child pairs at which the future values are used. Initially,
$A$ consists of the child pairs $(i',j')\in i_t^+\times j_t^+$ whose future values are known: the leaf pairs, where $F_T=0$, the
pairs to which~\eqref{eq:chain} applies, and the pairs whose values have been stored. The
initial matrix is
\begin{equation}\label{eq:alg-init}
\widehat G_{i'j'}=\begin{cases}c(x_{i'},y_{j'})+F_{t+1}(i',j'),&(i',j')\in A,\\
c(x_{i'},y_{j'})+L_{t+1}(i',j'),&(i',j')\notin A.\end{cases}
\end{equation}
Each entry of $G$ requires the future value of a child pair, which is again an OT problem of the
form~\eqref{eq:future-dpp}. It is computed by the same procedure,
\begin{equation}\label{eq:alg-refine}
F_{t+1}(i',j')=\mathrm{Value}(t+1,i',j'),\qquad
\widehat G_{i'j'}=c(x_{i'},y_{j'})+F_{t+1}(i',j').
\end{equation}
This gives Algorithm~\ref{alg:lazy}, in which
the procedure $\mathrm{Value}(t,i_t,j_t)$ returns
$F_t(i_t,j_t)$ and is called once at the root pair. Unlike the DPP~\eqref{eq:intro-dpp}, which
computes the values at all node pairs from the leaves upward, it starts from the root and calls
itself at a child pair only when that pair is in the support of the optimal solution corresponding to $\widehat{G}$. The child
pairs outside the supports keep their lower bounds and are never visited. Thus
Algorithm~\ref{alg:lazy} is a depth-first traversal of the node pairs that visits only the
child pairs in the supports of the optimal solutions of successive problems with lower bounds.

\begin{algorithm}[!htbp]
\caption{Certified lazy DPP for solving~\eqref{eq:intro-lp}}\label{alg:lazy}
\begin{algorithmic}[1]
\REQUIRE lower bounds $L_{t+1}\leq F_{t+1}$, $0\leq t<T$.
\ENSURE the optimal value $F_0(i_0,j_0)$ and the stored transition plans.
\STATE $F_T(i,j)\leftarrow0$ for all leaf pairs $(i,j)\in\cI_T\times\cJ_T$ \COMMENT{leaves}
\STATE $F_0(i_0,j_0)\leftarrow\mathrm{Value}(0,i_0,j_0)$ \COMMENT{root call}
\end{algorithmic}
\smallskip
\par\noindent\textbf{Procedure} $\mathrm{Value}(t,i_t,j_t)$, which returns $F_t(i_t,j_t)$:\par
\begin{algorithmic}[1]
\STATE $A\leftarrow$ child pairs with known future values;\ \ $\widehat G\leftarrow$~\eqref{eq:alg-init}
\COMMENT{lower bounds}
\STATE $\gamma\leftarrow$ an optimal solution of $\OT(P(\cdot\mid i_t),Q(\cdot\mid j_t);\widehat G)$
\COMMENT{OT problem, Section~\ref{sec:otsolve}}
\WHILE[certificate]{$\operatorname{supp}\gamma\not\subseteq A$}
\FOR{$(i',j')\in\operatorname{supp}\gamma\setminus A$}
\STATE update $F_{t+1}(i',j')$ and $\widehat G_{i'j'}$ by~\eqref{eq:alg-refine};\ \ $A\leftarrow A\cup\{(i',j')\}$
\COMMENT{recursion}
\ENDFOR
\STATE $\gamma\leftarrow$ an optimal solution of $\OT(P(\cdot\mid i_t),Q(\cdot\mid j_t);\widehat G)$
\COMMENT{re-solve}
\ENDWHILE
\STATE store $\gamma$;\ \ $F_t(i_t,j_t)\leftarrow\inprod{\widehat G}{\gamma}$
\RETURN $F_t(i_t,j_t)$
\end{algorithmic}
\end{algorithm}

\begin{proposition}[Termination and optimality]\label{prop:lazy}
Suppose that the cost is given by~\eqref{eq:stagecost}, and that
$L_{t+1}\leq F_{t+1}$ entrywise for $0\leq t<T$. Then the following
statements hold for Algorithm~\ref{alg:lazy}.
\textup{(i)}~(Optimal value.) Every call $\mathrm{Value}(t,i_t,j_t)$ terminates after at
most $|i_t^+||j_t^+|$ iterations of its while loop, and returns $F_t(i_t,j_t)$. In
particular, Algorithm~\ref{alg:lazy} returns the optimal value
$V_0(i_0,j_0)$ of~\eqref{eq:intro-lp}. \textup{(ii)}~(Optimal solution.) The stored matrices determine an optimal solution $\pi$
of~\eqref{eq:intro-lp} by the product~\eqref{eq:product}.
\end{proposition}
\beginproof
\textup{(i)} We prove by backward induction on $t$ that every call
$\mathrm{Value}(t,i_t,j_t)$ terminates, returns $F_t(i_t,j_t)$, and stores an
optimal solution $\gamma$ of the OT problem~\eqref{eq:future-dpp}. Let $G$ be the
matrix in Proposition~\ref{prop:future}(i). Suppose that the claim holds
at stage $t+1$, which is trivial for $t+1=T$ since $F_T=0$ and no call is
made. Then $\widehat G_{i'j'}=G_{i'j'}$ for $(i',j')\in A$, by $F_T=0$,
\eqref{eq:chain} and the induction hypothesis, 
otherwise, $\widehat G_{i'j'}\leq G_{i'j'}$ by $L_{t+1}\leq F_{t+1}$,
and
the entries~\eqref{eq:alg-refine} are the entries of $G$, by the induction hypothesis.
Hence $\widehat G\leq G$ with equality on $A$ throughout. Each iteration of the while loop adds
at least one pair to $A$, so the loop stops after at most $|i_t^+||j_t^+|$ iterations with
$\operatorname{supp}\gamma\subseteq A$. By Lemma~\ref{lem:certificate}, $\gamma$ is an optimal
solution of~\eqref{eq:future-dpp} and $\inprod{\widehat G}{\gamma}=F_t(i_t,j_t)$. This proves the claim.
Taking $t=0$ and using $F_0(i_0,j_0)=V_0(i_0,j_0)$ and
Proposition~\ref{prop:dpp}(i), we obtain the optimal value.

\textup{(ii)} At every node pair $(i_t,j_t)$ at which a matrix $\gamma$ is stored, set
$\pi_{t+1}(\cdot,\cdot\mid i_t,j_t)\coleq\gamma$, otherwise,
let
$\pi_{t+1}(\cdot,\cdot\mid i_t,j_t)$ be an optimal solution of the OT problem
in~\eqref{eq:intro-dpp}. By~\textup{(i)} and Proposition~\ref{prop:future}(i), every stored
$\gamma$ is an optimal solution of the OT problem in~\eqref{eq:intro-dpp} at its
node pair. Hence every $\pi_{t+1}(\cdot,\cdot\mid i_t,j_t)$ is optimal in~\eqref{eq:intro-dpp},
and by Proposition~\ref{prop:dpp}(ii), the product~\eqref{eq:product} is an optimal
solution $\pi$ of~\eqref{eq:intro-lp}. By~\eqref{eq:blockprod}, $\pi$ depends only on the
transition plans at node pairs with $\pi(i_t,j_t)>0$. Starting from the root pair, at which a
matrix is stored, every child pair in the support of a stored matrix is either a leaf pair, a pair at
which a matrix is stored, or a pair to which~\eqref{eq:chain} applies. 
At every descendant pair of a pair of the last kind, one of the two nodes has exactly one child, and the only 
feasible transition plan there is optimal and unique.
Hence $\pi$ is determined by the stored matrices.
\endproof

\subsection{Number of OT problems solved}\label{sec:work}
Proposition~\ref{prop:lazy} shows that Algorithm~\ref{alg:lazy} returns the optimal value for any
lower bounds $L_{t+1}\leq F_{t+1}$. We now bound the number of OT problems that it solves. At a node
pair $(i_t,j_t)$, the call $\mathrm{Value}(t,i_t,j_t)$ solves a sequence of OT problems with the cost
matrices $\widehat G$ in~\eqref{eq:alg-init}, and calls $\mathrm{Value}$ only at the child pairs in the
supports of their optimal solutions $\gamma$. We first show that every such $\gamma$ is nearly optimal
for the true cost matrix $G$, with an error at most the largest error of the lower bounds at the child
pairs.

\begin{proposition}[Near-optimal transition plans]\label{prop:visit}
Suppose that the cost is given by~\eqref{eq:stagecost} and that $L_{t+1}\leq F_{t+1}$ for $0\leq t<T$.
Let $\mathrm{Value}(t,i_t,j_t)$ be called, let $G$ be the matrix in Proposition~\ref{prop:future}(i), and
let
\begin{equation}\label{eq:eps}
\varepsilon\coleq\max_{(i',j')\in i_t^+\times j_t^+}\big(F_{t+1}(i',j')-L_{t+1}(i',j')\big).
\end{equation}
Then every matrix $\gamma$ computed by $\mathrm{Value}(t,i_t,j_t)$ satisfies
$\inprod{G}{\gamma}\leq F_t(i_t,j_t)+\varepsilon$.
\end{proposition}
\beginproof
Let $a\coleq P(\cdot\mid i_t)$ and $b\coleq Q(\cdot\mid j_t)$. Each $\gamma$ is an optimal solution of
$\OT(a,b;\widehat G)$ for the current matrix $\widehat G$ in~\eqref{eq:alg-init}, which equals $G$ on $A$
and $G-(F_{t+1}-L_{t+1})$ outside $A$. Hence $G-\varepsilon ee^\top\leq\widehat G\leq G$. Since
$\inprod{ee^\top}{\gamma}=1$, Proposition~\ref{prop:future}(i) gives
$\inprod{G}{\gamma}\leq\inprod{\widehat G}{\gamma}+\varepsilon=\OT(a,b;\widehat G)+\varepsilon\leq
\OT(a,b;G)+\varepsilon=F_t(i_t,j_t)+\varepsilon$.
\endproof

We call such a matrix $\gamma$ an $\varepsilon$-optimal solution of~\eqref{eq:future-dpp}. The OT
solvers of Section~\ref{sec:otsolve} return vertices of $\Pi(a,b)$, where $a\coleq P(\cdot\mid i_t)$ and
$b\coleq Q(\cdot\mid j_t)$. Hence Algorithm~\ref{alg:lazy} visits only child pairs in the supports of
$\varepsilon$-optimal vertices. The more accurate the lower bounds are, the smaller $\varepsilon$ is, and
the fewer vertices are $\varepsilon$-optimal. To quantify this, let $\gamma^*$ be an optimal vertex
of~\eqref{eq:future-dpp}, and let $\Delta(i_t,j_t)$ be the smallest difference $\inprod{G}{\gamma}-\inprod{G}{\gamma^*}$ over the
vertices $\gamma\neq\gamma^*$ of $\Pi(a,b)$, with $\Delta(i_t,j_t)=+\infty$ if $\gamma^*$ is the only
vertex.

\begin{lemma}\label{lem:one-round}
Suppose that the assumptions of Proposition~\ref{prop:visit} hold. If
$\varepsilon<\Delta(i_t,j_t)$, with $\varepsilon$ in~\eqref{eq:eps}, then every
OT problem solved by $\mathrm{Value}(t,i_t,j_t)$ has the unique optimal solution $\gamma^*$. Hence
$\mathrm{Value}(t,i_t,j_t)$ solves at most two OT problems, calls $\mathrm{Value}(t+1,i',j')$ only at
child pairs $(i',j')\in\operatorname{supp}\gamma^*$, and stores $\gamma^*$.
\end{lemma}
\beginproof
As in the proof of Proposition~\ref{prop:visit}, every matrix $\widehat G$ of these OT problems
satisfies $G-\varepsilon ee^\top\leq\widehat G\leq G$. For every vertex $\gamma\neq\gamma^*$ of
$\Pi(a,b)$, we have $\inprod{\widehat G}{\gamma}\geq\inprod{G}{\gamma}-\varepsilon\geq
F_t(i_t,j_t)+\Delta(i_t,j_t)-\varepsilon>F_t(i_t,j_t)\geq\inprod{\widehat G}{\gamma^*}$. Since the set of
optimal solutions of an OT problem is a face of $\Pi(a,b)$, it is $\{\gamma^*\}$. Hence the first OT
problem gives $\gamma^*$, and the loop calls $\mathrm{Value}(t+1,i',j')$ only at
$(i',j')\in\operatorname{supp}\gamma^*\setminus A$. The second OT problem gives $\gamma^*$ again, whose
support is then contained in $A$, so the loop stops and $\mathrm{Value}$ stores $\gamma^*$.
\endproof

Lemma~\ref{lem:one-round} describes the best case at a node pair. The first OT problem already
selects $\gamma^*$, and the second one only confirms the certificate after the values in
$\operatorname{supp}\gamma^*$ have been computed. Applying it at every node pair reached from the root
pair gives the following bounds.

\begin{theorem}[Number of OT problems]\label{thm:work}
Suppose that the assumptions of Proposition~\ref{prop:visit} hold and that every OT problem is
solved by a vertex solution. Let $\varepsilon$ be given by~\eqref{eq:eps} at each node pair, and let $\pi$ be the
optimal solution of~\eqref{eq:intro-lp} in Proposition~\ref{prop:lazy}(ii).
\begin{enumerate}[label=\textup{(\roman*)},leftmargin=*]
\item For any lower bounds $L_{t+1}\leq F_{t+1}$, every call $\mathrm{Value}(t,i_t,j_t)$ calls
$\mathrm{Value}$ only at child pairs in the supports of $\varepsilon$-optimal vertices
of~\eqref{eq:future-dpp}, and it solves at most one OT problem more than the number of these calls.
\item If $\varepsilon<\Delta(i_t,j_t)$ at every node pair $(i_t,j_t)$ with $t<T$ and
$\pi(i_t,j_t)>0$, then Algorithm~\ref{alg:lazy} calls $\mathrm{Value}$ only at node pairs with
$\pi(i_t,j_t)>0$, and it solves at most two OT problems at each of them.
\item If, in addition, every node with $t<T$ has $\eta\geq2$ children, then at most $(2\eta-1)^t$ node
pairs at stage $t$ have $\pi(i_t,j_t)>0$, whereas the DPP~\eqref{eq:intro-dpp} solves $\eta^{2t}$ OT
problems at stage $t<T$.
\end{enumerate}
\end{theorem}

\beginproof
\textup{(i)} The first statement follows from Proposition~\ref{prop:visit}, since the computed
matrices $\gamma$ are vertices. Each iteration of the while loop calls $\mathrm{Value}$ at least once,
which gives the second statement.

\textup{(ii)} On scenario trees, every node pair other than the root pair has one parent pair, and
$\mathrm{Value}(t+1,i',j')$ is called only in~\eqref{eq:alg-refine} at the parent pair of $(i',j')$. We
show by induction on $t$ that $\mathrm{Value}(t,i_t,j_t)$ is called only if $\pi(i_t,j_t)>0$. This holds
for the root pair, since $\pi(i_0,j_0)=1$. Let $\mathrm{Value}(t,i_t,j_t)$ be called with
$\pi(i_t,j_t)>0$. By Lemma~\ref{lem:one-round}, it solves at most two OT problems, stores $\gamma^*$,
and calls $\mathrm{Value}(t+1,i',j')$ only at $(i',j')\in\operatorname{supp}\gamma^*$. For these pairs,
Proposition~\ref{prop:lazy}(ii) and~\eqref{eq:blockprod} give $\pi(i',j')=\pi(i_t,j_t)\gamma^*_{i'j'}>0$.

\textup{(iii)} Since every node with $t<T$ has $\eta\geq2$ children,~\eqref{eq:chain} applies to no
node pair before stage $T$, and every node pair at stage $t<T$ with $\pi(i_t,j_t)>0$ is visited. By~(ii)
and~\eqref{eq:blockprod}, the child pairs with positive mass of such a pair are those in the support of
the vertex $\gamma^*$, which has at most $2\eta-1$ positive entries~\cite[Theorem 8.1.2]{Brualdi2006}.
Hence the number of node pairs with positive mass grows at most by the factor $2\eta-1$ from one stage
to the next. The DPP~\eqref{eq:intro-dpp} solves one OT problem at each of the $\eta^{2t}$ node pairs at
stage $t<T$.
\endproof

Since $\Delta(i_t,j_t)>0$ whenever~\eqref{eq:future-dpp} has a unique optimal solution, the
condition in (ii) holds for sufficiently accurate lower bounds at such node pairs. This does not exclude
trees with equal transition probabilities. However, the condition does not make the problem easy. Unlike in a
standard OT problem, the costs at a node pair are the values of its child pairs, which are unknown.
Hence even if the supports of the optimal transition plans were known, the values of all node pairs with
positive mass would still have to be computed from the leaves upward. Theorem~\ref{thm:work}(ii) shows
that Lazy-DPP then solves OT problems at no other node pairs.

\subsection{Relation to heuristic search}\label{sec:heuristic}
The recursion~\eqref{eq:intro-dpp} is a finite-horizon Markov decision process whose states are
the node pairs and whose actions are the transition plans~\cite{moulos2020bicausal,bayraktar2025fitted}.
With the vertices of the transportation polytopes as actions, it can be viewed as an additive AND/OR
graph, and Algorithm~\ref{alg:lazy} is related to the heuristic search methods AO*, LAO* and
LDFS~\cite{martelli1973additive,hansen2001lao,bonet2006learning}, which also expand only the states
reached by the current best solution under admissible lower bounds. Lemma~\ref{lem:certificate} is
analogous to the termination rule of lazy shortest path search~\cite{dellin2016unifying}, in which the
edge weights are given, whereas in Algorithm~\ref{alg:lazy} they are values of child pairs computed by
the same algorithm. Couplings at pairs of states are also used to compute bisimilarity distances and OT
distances between stationary Markov
chains~\cite{bacci2017onthefly,tang2016computing,oconnor2022optimal,calo2024bisimulation}, which are
fixed points on cyclic state spaces. The on-the-fly method of Bacci et al.~\cite{bacci2017onthefly} for
bisimilarity distances also constructs couplings only at the pairs of states reached by the support of
the current coupling. It computes a discounted fixed point on a cyclic state space by improving upper
estimates, whereas Lazy-DPP uses lower bounds on a finite tree, which certify the optimal value and give
the bound in Theorem~\ref{thm:work}.

Applied to the recursion~\eqref{eq:intro-dpp}, these methods face two difficulties. First, they
compare the actions at a state one by one, whereas the transportation polytope at a node pair whose
nodes have $\eta$ children each has $\eta!$ vertices when the marginals are uniform. Second, the number
of states that they expand depends on the heuristic estimates and can include all $\eta^{2t}$ node
pairs at stage $t$ of this graph. Algorithm~\ref{alg:lazy}
addresses both difficulties. It selects the best transition plan at a node pair by solving one OT
problem with warm starts (Section~\ref{sec:otsolve}) instead of comparing vertices. Moreover, its lower bounds are
derived from the problem, are exact on single paths and certify the optimal value
(Remark~\ref{rem:consistent}), and the sparsity of the vertices of transportation polytopes bounds the
number of visited node pairs at stage $t$ by $(2\eta-1)^t$ for sufficiently accurate lower bounds in Theorem~\ref{thm:work} and the size of the
barycenter tree in Section~\ref{sec:barycenter}.

\section{Implementation}\label{sec:impl}
In this section, we describe the ingredients that make Algorithm~\ref{alg:lazy} efficient:
computable lower bounds (Section~\ref{sec:bounds}) and the solution of the OT problems
(Section~\ref{sec:otsolve}).
We call the implementation of Algorithm~\ref{alg:lazy} with these ingredients Lazy-DPP.

\subsection{Computable lower bounds}\label{sec:bounds}
Algorithm~\ref{alg:lazy} requires lower bounds $L_{t+1}\leq F_{t+1}$ that are much cheaper
than the values themselves. We derive them from Proposition~\ref{prop:future}(ii).
The values $w_s$ are OT problems between the stagewise marginals of two
subtrees, which are as large as the subtrees. We therefore use the
following computable lower bounds $\ell_s(i_t,j_t)\leq w_s(i_t,j_t)$. For a node
$i_t$ and $s>t$, define the conditional mean and variance
\begin{equation*}
m_s(i_t)\coleq\sum_{i_s\in\cI_s(i_t)}P(i_s\mid i_t)\,x_{i_s},\qquad
\sigma_s(i_t)^2\coleq\sum_{i_s\in\cI_s(i_t)}P(i_s\mid i_t)\,\|x_{i_s}-m_s(i_t)\|^2,
\end{equation*}
and define $\widetilde m_s(j_t)$ and $\widetilde\sigma_s(j_t)$ for the second tree in the same
way. Setting $P(i_s\mid i')\coleq0$ for $i_s\notin\cI_s(i')$, we have $P(i_s\mid i_t)=\sum_{i'\in i_t^+}P(i_s\mid i')P(i'\mid i_t)$. Hence the means and
second moments of all nodes are computed by one backward pass over each
tree, and they require $\sum_{t=0}^{T-1}(T-t)|\cI_t|$ vectors and scalars.
\begin{enumerate}[leftmargin=*,label=(\alph*)]
\item (Quadratic cost.) Let $c(x,y)=\|x-y\|^2$. For every
$\gamma\in\Pi(P_s(\cdot\mid i_t),Q_s(\cdot\mid j_t))$, 
\begin{equation*}
\sum_{i_s,j_s}\gamma_{i_sj_s}\|x_{i_s}-y_{j_s}\|^2=\|m_s-\widetilde m_s\|^2+\sigma_s^2+\widetilde\sigma_s^2
-2\sum_{i_s,j_s}\gamma_{i_sj_s}\inprod{x_{i_s}-m_s}{y_{j_s}-\widetilde m_s},
\end{equation*}
where $m_s=m_s(i_t)$, $\sigma_s=\sigma_s(i_t)$, $\widetilde m_s=\widetilde m_s(j_t)$ and
$\widetilde\sigma_s=\widetilde\sigma_s(j_t)$. By the Cauchy--Schwarz inequality, the last sum is at
most $\sigma_s\widetilde\sigma_s$. Hence $\ell_s(i_t,j_t)\coleq\|m_s-\widetilde m_s\|^2+(\sigma_s-\widetilde\sigma_s)^2\leq w_s(i_t,j_t)$,
which is the Gelbrich bound~\cite{gelbrich1990formula} for $d=1$. For $d\geq2$, it is at most the Gelbrich bound but requires only the traces of
the covariance matrices. It can be computed in $O(d)$
operations.
\item (One-dimensional convex cost.) Let $d=1$ and $c(x,y)=h(x-y)$ with a convex
function $h:\R\to\R$. If the states of $\cI_s(i_t)$ and $\cJ_s(j_t)$ are sorted in
increasing order, then the matrix $G^s$ in \eqref{eq:ws} has the Monge property, and the
north-west corner rule~\cite{dantzig1963linear}, which fills the
cells greedily starting from the upper left cell, gives an optimal solution of the OT problem
defining $w_s$~\cite{burkard1996perspectives}. Hence $w_s(i_t,j_t)$ is
computed in $O(|\cI_s(i_t)|+|\cJ_s(j_t)|)$ operations from the sorted
states.
\item (General cost.) Let $u\in\R^{|\cI_s|}$ and $v\in\R^{|\cJ_s|}$ satisfy
$u_{i_s}+v_{j_s}\leq c(x_{i_s},y_{j_s})$ for all $i_s\in\cI_s$ and $j_s\in\cJ_s$. By weak duality
for the OT problem defining $w_s$, we have $\ell_s(i_t,j_t)\coleq\sum_{i_s\in\cI_s(i_t)}P(i_s\mid i_t)\,u_{i_s}+\sum_{j_s\in\cJ_s(j_t)}Q(j_s\mid j_t)\,v_{j_s}\leq w_s(i_t,j_t)$.
We take $(u,v)$ as an optimal dual solution of the OT problem between
the stage-$s$ marginals of the two whole trees, made feasible by two
$c$-transforms. The expectations of $u$
and $v$ are computed by the backward pass above.
\end{enumerate}
For a child pair $(i',j')\in i_t^+\times j_t^+$, Proposition~\ref{prop:future}(ii)
gives the lower bound $L_{t+1}(i',j')\coleq\sum_{s=t+2}^T\ell_s(i',j')\leq F_{t+1}(i',j')$,
where $\ell_s$ is the largest of the applicable bounds in (a)--(c), and
$L_T=F_T=0$. When one of the subtrees below $i'$ and $j'$ consists of a
single path, \eqref{eq:chain} gives $F_{t+1}(i',j')$, and for the
quadratic cost, when the subtree below $j'$ is a single path, this value is $F_{t+1}(i',j')=\sum_{s=t+2}^T\big(\|m_s(i')-y_{j_s}\|^2+\sigma_s(i')^2\big)$,
computed from the moments without recursion.

\begin{remark}[Optimality certificate]\label{rem:consistent}
The optimality of $\pi$ in Proposition~\ref{prop:lazy}(ii) can be certified by a lower bound on the
optimal value of~\eqref{eq:intro-lp} that equals $\inprod{C}{\pi}$. By the DPP~\eqref{eq:future-dpp},
such a lower bound is given by one value $v_t(i_t,j_t)$ per node pair, with $v_T=0$ and the inequalities
$v_t(i_t,j_t)\leq\sum_{i',j'}\gamma_{i'j'}\big(c(x_{i'},y_{j'})+v_{t+1}(i',j')\big)$ for every
$\gamma\in\Pi(P(\cdot\mid i_t),Q(\cdot\mid j_t))$, since backward induction then gives $v_t\leq F_t$.
These inequalities cannot be checked directly, since Algorithm~\ref{alg:lazy} does not visit most node
pairs. Instead, we take as $v$ the values used by Algorithm~\ref{alg:lazy} at the visited node pairs and
at the pairs in the sets $A$ and their descendants, and the lower bounds at the other node pairs. The inequalities hold at the
visited pairs by the OT problems solved there, and at the other pairs because the bounds (a)--(c) satisfy
\begin{equation*}
L_t(i_t,j_t)\leq\sum_{i',j'}\gamma_{i'j'}\big(c(x_{i'},y_{j'})+L_{t+1}(i',j')\big)
\end{equation*}
for every node pair and every such $\gamma$. This holds for (a) by the Cauchy--Schwarz inequality, for (b)
since a mixture of couplings at the child pairs is a coupling at $(i_t,j_t)$, and for (c) by linearity,
and it is preserved by the maximum of these bounds. Since the value at the root pair equals the objective
value of $\pi$, these values certify the optimality of $\pi$ without forming the inequalities at the
unvisited pairs.
\end{remark}

\subsection{Solving the OT problems}\label{sec:otsolve}
Algorithm~\ref{alg:lazy} solves many small OT problems, and the same OT problem is solved
again after its cost matrix is increased in the while loop. We compute an optimal solution of each OT problem.
The following problems have closed-form solutions.
\begin{itemize}[leftmargin=*]
\item (Last stage.) At $t=T-1$, the cost matrix in~\eqref{eq:future-dpp} is
$G_{i'j'}=c(x_{i'},y_{j'})$. If $d=1$ and $c(x,y)=h(x-y)$ with a convex function $h$, the
north-west corner rule after sorting the states gives an optimal solution, as in~(b) of
Section~\ref{sec:bounds}, without forming $G$.
\item (Pairs without coupling choice.) If, at every stage $s<T-1$ below a node pair, every
node of the subtree of $i_t$ or every node of the subtree of $j_t$ has a single child, then every
OT problem below this pair before stage $T-1$ has a single row or column. We then evaluate the
value of the pair by a depth-first traversal over the subtree pair without lower bounds. 
\end{itemize}

All other problems are solved by Algorithm~\ref{alg:ot}, which combines three
ingredients.
\begin{itemize}[leftmargin=*]
\item (Bregman ADMM.) For a large problem, we first estimate the dual solution by a few
iterations of the Bregman ADMM for OT~\cite{hou2026otbadmm}, whose primal and dual updates have
closed forms and cost $O(mn)$ operations per iteration.
\item (Support identification.) As in~\cite{hou2026lcot}, the estimated dual solution
identifies a small set of about $3(m+n)$ cells with the smallest reduced costs, and we solve
the problem restricted to these cells. Pricing all cells then certifies optimality, or adds the
cells with negative reduced costs and repeats.
\item (Transportation simplex.) The restricted problems, and the problems with at most $64$ rows and columns, are solved by the transportation simplex method~\cite{dantzig1963linear}
with Dantzig's pricing rule, which returns an optimal basis and a dual solution $(\alpha,\beta)$. When the same OT problem is solved again in
Algorithm~\ref{alg:lazy}, only entries of its cost matrix have increased, so the previous optimal
basis remains feasible, and the method is restarted from it.
\end{itemize}

\begin{algorithm}[!htbp]
\caption{Optimal solution of an OT problem $\OT(a,b;G)$}\label{alg:ot}
\begin{algorithmic}[1]
\REQUIRE $a\in\R^m$, $b\in\R^n$, $G\in\R^{m\times n}$, and the previous optimal basis $\mathcal B$, if any.
\ENSURE an optimal solution $\gamma$ and an optimal dual solution $(\alpha,\beta)$.
\IF[small problem]{$\max\{m,n\}\leq64$}
\RETURN the transportation simplex solution, started from $\mathcal B$ if given
\ENDIF
\IF[dual estimate]{$\mathcal B$ is given}
\STATE $(\alpha,\beta)\leftarrow$ the dual solution of $\mathcal B$
\ELSE
\STATE $(\alpha,\beta)\leftarrow$ a few Bregman ADMM iterations;\ \ $\mathcal B\leftarrow$ the north-west corner basis
\ENDIF
\STATE $E\leftarrow\mathcal B\cup\{\text{about }3(m+n)\text{ cells with the smallest }G_{ij}-\alpha_i-\beta_j\}$
\COMMENT{candidate set}
\REPEAT
\STATE $(\gamma,\alpha,\beta,\mathcal B)\leftarrow$ transportation simplex on $E$, started from $\mathcal B$ 
\COMMENT{restricted problem}
\STATE $E\leftarrow E\cup\{(i,j)\mid G_{ij}-\alpha_i-\beta_j<0\}$ \COMMENT{pricing}
\UNTIL{$G_{ij}-\alpha_i-\beta_j\geq0$ for all $(i,j)$}
\RETURN $\gamma$ and $(\alpha,\beta)$
\end{algorithmic}
\end{algorithm}

When Algorithm~\ref{alg:ot} returns, all reduced costs are nonnegative, so $\gamma$ is an optimal
solution of $\OT(a,b;G)$ by complementary slackness.

\section{Extensions and applications}\label{sec:ext}
In this section, we show that the lazy DPP returns the optimal value for general OT recursions
(Section~\ref{sec:nested}), and apply it to path costs that are not stage-additive
(Section~\ref{sec:pathcost}), adapted barycenters (Section~\ref{sec:barycenter}) and scenario tree reduction
(Section~\ref{sec:app-reduction}).

\subsection{General OT recursions}\label{sec:nested}
The lazy DPP does not rely on the specific structure of adapted OT. It applies to every
recursion in which the value of a state is the optimal value of an LP over a fixed polytope, with
costs given by the values of its children. We now define this class.

\begin{definition}[OT recursion]\label{def:nested}
Let $\cS$ be a finite set of states with a root $s_0\in\cS$, and let each state
$s\in\cS$ have a finite set $s^+\subseteq\cS$ of children, such that the graph with
the edges from $s$ to $s^+$ has no directed cycles. A state without children is
terminal. For every nonterminal state $s$, let $\Pi(s)\subseteq\R^{|s^+|}_+$, whose entries are indexed by $s^+$, be a nonempty
polytope and let $c(s,s')\in\R$, $s'\in s^+$, be given constants. The OT
recursion defines the values
\begin{equation}\label{eq:nested}
F(s)\coleq\min\Big\{\sum_{s'\in s^+}\gamma_{s'}\big(c(s,s')+F(s')\big)\ \Big|\ \gamma\in\Pi(s)\Big\}
\end{equation}
for nonterminal states $s$, and $F(s)\coleq0$ for terminal states $s$, where $\gamma_{s'}$ denotes
the entry of $\gamma$ for the child $s'$.
\end{definition}

The recursion~\eqref{eq:future-dpp} is an OT recursion: with $s=(i_t,j_t)$,
$s^+=i_t^+\times j_t^+$, $\gamma_{s'}=\gamma_{i'j'}$ for $s'=(i',j')$, $c(s,s')=c(x_{i'},y_{j'})$ and
$\Pi(s)=\Pi(P(\cdot\mid i_t),Q(\cdot\mid j_t))$, the problem in~\eqref{eq:nested} is the OT problem
in~\eqref{eq:future-dpp}.

\begin{proposition}[Optimality for OT recursions]\label{rem:nested}
Let $L(s)\leq F(s)$ for all $s\in\cS$. Then Algorithm~\ref{alg:lazy}, with states in place of
node pairs, $\Pi(s)$ in place of $\Pi(P(\cdot\mid i_t),Q(\cdot\mid j_t))$ and $L$ in place of
$L_{t+1}$, terminates, returns $F(s_0)$, and stores an optimal solution of the problem
in~\eqref{eq:nested} at each state at which an OT problem is solved.
\end{proposition}
\beginproof
Lemma~\ref{lem:certificate} holds with $\Pi(a,b)$ replaced by any subset of the nonnegative
orthant, since its proof uses only $\gamma'\geq0$. Hence the proof of Proposition~\ref{prop:lazy}(i)
applies, with backward induction on the length of the longest path from a state to a terminal
state in place of induction on $t$.
\endproof

Proposition~\ref{rem:nested} also applies to OT recursions that are not adapted OT problems, such as the tree mover's distance between graphs~\cite{chuang2022tree}, whose states are triples of two nodes and a depth and whose feasible sets depend only on the degrees of the two nodes.

\subsection{Costs that are not stage-additive}\label{sec:pathcost}
Some costs used in the literature are not stage-additive, for example the distance between
the paths~\cite{qu2021entropic},
\begin{equation}\label{eq:euclid-path}
C_{ij}\coleq\big\|(x_{i_1}-y_{j_1},\ldots,x_{i_T}-y_{j_T})\big\|^r
=\Big(\sum_{s=1}^T\|x_{i_s}-y_{j_s}\|^2\Big)^{r/2},\qquad r\geq1,
\end{equation}
which equals~\eqref{eq:cost} for $r=2$ but is not of the form~\eqref{eq:stagecost} for
$r\neq2$. Recall that $(i_1,\ldots,i_T)$ denotes the path from the root to the leaf node $i$, and $(j_1,\ldots,j_T)$ that of the leaf node $j$.
Since every node pair has unique ancestor pairs, the values $V_t$ of the
DPP~\eqref{eq:intro-dpp} form an OT recursion with the node pairs as states, the costs $C_{ij}$ at
the leaf pairs and zero costs at the other child pairs. Hence, by Proposition~\ref{rem:nested},
Algorithm~\ref{alg:lazy} applies to~\eqref{eq:intro-dpp} directly, given lower bounds on $V_{t+1}$.
The following proposition gives such bounds.

\begin{proposition}[Lower bounds for path costs]\label{prop:path-lb}
Let the cost be~\eqref{eq:euclid-path} with $r\geq1$, let $\theta\coleq\min\{r,2\}$, and let
$(i_t,j_t)\in\cI_t\times\cJ_t$ with $0\leq t<T$. For $t<s\leq T$, let $W_{\theta,s}(i_t,j_t)$ be the
Wasserstein distance of order $\theta$ between the stage-$s$ marginals $P_s(\cdot\mid i_t)$ and
$Q_s(\cdot\mid j_t)$ for the cost $(\|x_{i_s}-y_{j_s}\|^\theta)_{i_s\succ i_t, j_s\succ j_t}$. Then the following statements hold.
\textup{(i)}~(Lower bound.)
\begin{equation}\label{eq:euclid-lb}
V_t(i_t,j_t)\geq\Big(\sum_{s=1}^t\|x_{i_s}-y_{j_s}\|^2+\sum_{s=t+1}^TW_{\theta,s}(i_t,j_t)^2\Big)^{r/2},
\end{equation}
and~\eqref{eq:euclid-lb} holds with $W_{\theta,s}$ replaced by any nonnegative lower bound on it. \textup{(ii)}~(Single path.) If the subtree below $j_t$ is a single path to the leaf $j$, then
$V_t(i_t,j_t)=\sum_{i\succ i_t}P(i\mid i_t)\,C_{ij}$, and the same holds with the two trees
exchanged.
\end{proposition}

\beginproof
Let $\kappa$ be the product of optimal transition plans below $(i_t,j_t)$ in the proof of
Proposition~\ref{prop:future}(ii). That proof does not use~\eqref{eq:stagecost} and
shows that the weights $\kappa(i,j)\geq0$ of the leaf pairs below $(i_t,j_t)$ sum to one,
that the matrices $\kappa_s\coleq(\kappa(i_s,j_s))_{i_s\in \cI_s(i_t), j_s\in \cJ_s(j_t)}$ of their stage-$s$ block sums belong to
$\Pi(P_s(\cdot\mid i_t),Q_s(\cdot\mid j_t))$ for $t<s\leq T$, and that
$V_t(i_t,j_t)=\sum_{i,j}\kappa(i,j)\,C_{ij}$. Let
$\Phi(z)\coleq\big(\sum_{s=1}^Tz_s^{2/\theta}\big)^{r/2}=\|z\|_{2/\theta}^{r/\theta}$ for $z\in\R^T_+$. Then $\Phi$ is convex and
nondecreasing in each argument on $\R^T_+$, since $2/\theta\geq1$, $\|\cdot\|_{2/\theta}$ is a norm that is
nondecreasing in each argument on $\R^T_+$ and $\tau\mapsto\tau^{r/\theta}$ is convex and
nondecreasing on $[0,\infty)$ for $r/\theta\geq1$. For a leaf pair $(i,j)$, let
$z(i,j)\coleq(\|x_{i_s}-y_{j_s}\|^\theta)_{s=1}^T$, so that $C_{ij}=\Phi(z(i,j))$, and let
$\bar z\coleq\sum_{i,j}\kappa(i,j)\,z(i,j)$. Then $\bar z_s=\|x_{i_s}-y_{j_s}\|^\theta$ for $s\leq t$, and
$\bar z_s=\inprod{(\|x_{i_s}-y_{j_s}\|^\theta)_{i_s\in \cI_s(i_t), j_s\in \cJ_s(j_t)}}{\kappa_s}\geq W_{\theta,s}(i_t,j_t)^\theta$ for $s>t$, since $\kappa_s$ is
feasible for the OT problem defining $W_{\theta,s}$. By Jensen's inequality and the
monotonicity of $\Phi$,
\begin{equation*}
\begin{aligned}
V_t(i_t,j_t)&=\sum_{i,j}\kappa(i,j)\,\Phi\big(z(i,j)\big) \;\geq\;\Phi(\bar z)\\
&\geq\Phi\big(\|x_{i_1}-y_{j_1}\|^\theta,\ldots,\|x_{i_t}-y_{j_t}\|^\theta,W_{\theta,t+1}^\theta,\ldots,W_{\theta,T}^\theta\big),
\end{aligned}
\end{equation*}
which is~\eqref{eq:euclid-lb}, since $(\tau^\theta)^{2/\theta}=\tau^2$. The right-hand side does not
increase when $W_{\theta,s}$ is replaced by a smaller nonnegative number. If the subtree
below $j_t$ is a single path, then every transition plan below $(i_t,j_t)$ is unique, as in
the proof of Proposition~\ref{prop:future}(iii), and $\kappa(i,j)=P(i\mid i_t)$ for the
leaves $i\succ i_t$.
\endproof

\begin{remark}[The order $\theta$]
The order $\theta=\min\{r,2\}$ in~\eqref{eq:euclid-lb} cannot be increased in general: for $r<2$, the
bound with $W_{2,s}$ in place of $W_{\theta,s}$ can exceed $V_t$. For example, let $T=d=r=1$, let the first
tree have two leaves with states $0$ and $3$ and probabilities $\frac12$, and let the second tree have
one leaf with state $1$. Then $V_0=\frac32$, whereas this bound $W_{2,1}$ equals $(\frac52)^{1/2}>\frac32$.
\end{remark}

In Algorithm~\ref{alg:lazy}, statement~(i) gives the lower bounds and statement~(ii) takes the
role of~\eqref{eq:chain}. For $r=2$, \eqref{eq:euclid-lb} is
Proposition~\ref{prop:future}(ii). For $d=1$, the distances $W_{\theta,s}$ are computed
by the north-west corner rule after sorting, as in~(b) of Section~\ref{sec:bounds}. For $d\geq1$,
$W_{\theta,s}(i_t,j_t)\geq W_{1,s}(i_t,j_t)\geq\|m_s(i_t)-\widetilde m_s(j_t)\|$ by Jensen's inequality, and
$W_{2,s}(i_t,j_t)^2\geq\ell_s(i_t,j_t)$ with the Gelbrich bound~(a) of Section~\ref{sec:bounds}.

\subsection{Adapted Wasserstein barycenters}\label{sec:barycenter}\label{sec:bary-problem}\label{sec:bary-lazy}
We now apply the lazy DPP to the multicausal LP~\eqref{eq:intro-mc} of the barycenter
problem~\eqref{eq:intro-awb}. The tree $X^k$ has node sets $\cI^k_t$, children $(i^k_t)^+$,
transition probabilities $P^k$ and states $x^k_{i^k_t}\in\R^d$, with the notation of
Section~\ref{sec:trees}. A tuple of nodes at stage $t$ is
$u_t=(i^1_t,\ldots,i^N_t)\in\cU_t\coleq\cI^1_t\times\cdots\times\cI^N_t$, its $k$-th entry is
$u^k_t$, and its set of child tuples is $u_t^+\coleq(i^1_t)^+\times\cdots\times(i^N_t)^+$. The
cost of a leaf tuple $u$ in~\eqref{eq:intro-mc} is $C_u=\sum_{t=1}^Tc(u_t)$ with
\begin{equation}\label{eq:bary-cost}
c(u_t)\coleq\sum_{k=1}^N\lambda_k\big\|x^k_{u^k_t}-\bar x(u_t)\big\|^2=\sum_{1\leq k<l\leq N}\lambda_k\lambda_l\big\|x^k_{u^k_t}-x^l_{u^l_t}\big\|^2,
\qquad \bar x(u_t)\coleq\sum_{k=1}^N\lambda_kx^k_{u^k_t}.
\end{equation}
For probability vectors $a^k\in\R^{m_k}$, $k=1,\ldots,N$, let $\Pi(a^1,\ldots,a^N)$ be the set of nonnegative
arrays $\gamma\in\R^{m_1\times\cdots\times m_N}$ whose $k$-th marginal is $a^k$ for every $k$, and let
$\OT(a^1,\ldots,a^N;G)\coleq\min\{\inprod{G}{\gamma}\mid\gamma\in\Pi(a^1,\ldots,a^N)\}$. We define
$F_T\coleq0$ and
\begin{equation}\label{eq:tuple-dpp}
F_t(u_t)\coleq\OT\big(P^1(\cdot\mid u^1_t),\ldots,P^N(\cdot\mid u^N_t);\,G\big),\;\;
G_{u'}\coleq c(u')+F_{t+1}(u'),\ u'\in u_t^+,
\end{equation}
for $u_t\in\cU_t$ and $t=T-1,\ldots,0$, so that $m_k=|(u^k_t)^+|$ in each OT problem.

\begin{theorem}[{Multicausal DPP and barycenters~\cite[Theorem~3.2, Lemma~4.16, Theorem~4.19 and Example~4.23]{acciaio2024multicausal}}]\label{thm:awb}
Let $\pi^*_{t+1}(\cdot\mid u_t)$ be optimal transition plans of the OT problems in~\eqref{eq:tuple-dpp},
with product $\pi^*$. Then the following statements hold.
\textup{(i)}~The optimal value of~\eqref{eq:intro-mc} is $F_0(u_0)$, where $u_0$ is the tuple of roots, and
$\pi^*$ is an optimal solution of~\eqref{eq:intro-mc}. \textup{(ii)}~Let $Y^*$ be the tree whose nodes at stage $t$ are the tuples $u_t$ with $\pi^*(u_t)>0$, in which
the children of $u_t$ are the tuples $u'\in u_t^+$ with $\pi^*_{t+1}(u'\mid u_t)>0$, with these
transition probabilities, and in which the state of $u_t$ is $\bar x(u_t)$. Then $Y^*$ is an
optimal solution of~\eqref{eq:intro-awb}, and the optimal values of~\eqref{eq:intro-awb}
and~\eqref{eq:intro-mc} are equal.
\end{theorem}

\begin{remark}[Martingale trees]\label{rem:martingale}
In mathematical finance, scenario trees of an asset price are often martingales under a pricing measure,
and the barycenter of several such models should again be a pricing model. Suppose that every tree $X^k$ is a martingale, that is,
$\sum_{i'\in i^+}P^k(i'\mid i)\,x^k_{i'}=x^k_i$ for every node $i\in\cI^k_t$ with $1\leq t<T$. Then $Y^*$
is a martingale. Indeed, since the $k$-th marginal of $\pi^*_{t+1}(\cdot\mid u_t)$ is
$P^k(\cdot\mid u^k_t)$, we have $\sum_{u'\in u_t^+}\pi^*_{t+1}(u'\mid u_t)\,\bar x(u')=\sum_{k=1}^N\lambda_k
\sum_{i'\in(u^k_t)^+}P^k(i'\mid u^k_t)\,x^k_{i'}=\bar x(u_t)$. Hence the barycenter of several martingale models, such as the trees Martingale in
Section~\ref{sec:num-awb}, is again a martingale and can be used for pricing.
\end{remark}

\par\noindent\tb{Lower bounds.}
The feasible sets in~\eqref{eq:tuple-dpp} do not depend on 
the states $(x^k_{u^k_t})$ defining the costs, so~\eqref{eq:tuple-dpp}
is an OT recursion with the node tuples as states. By Proposition~\ref{rem:nested},
Algorithm~\ref{alg:lazy} returns the optimal value of~\eqref{eq:intro-mc} and the optimal
transition plans at all tuples with $\pi^*(u_t)>0$, which are all that is needed to build $Y^*$.
The following proposition gives lower bounds from the adapted OT problems between pairs of the
given trees. For $k<l$, let $F^{kl}_t$ denote the future value~\eqref{eq:future} of the trees $k$
and $l$ for $c(x,y)=\|x-y\|^2$.

\begin{proposition}[Pairwise lower bounds]\label{prop:pair-lb}
Let the cost be~\eqref{eq:bary-cost}. Then, for every $0\leq t\leq T$ and $u_t\in\cU_t$,
\begin{equation}\label{eq:pair-lb}
F_t(u_t)\geq\sum_{1\leq k<l\leq N}\lambda_k\lambda_l\,F^{kl}_t(u^k_t,u^l_t)
\geq\sum_{1\leq k<l\leq N}\lambda_k\lambda_l\sum_{s=t+1}^T\ell_s(u^k_t,u^l_t),
\end{equation}
where $\ell_s$ are the bounds of Section~\ref{sec:bounds} for trees $k$ and $l$.
\end{proposition}
\beginproof
By the DPP~\eqref{eq:tuple-dpp} applied to the subtrees below the
entries of $u_t$, the product $\kappa$ of optimal transition plans is a multicausal
coupling of these subtrees, and $F_t(u_t)=\sum_{s=t+1}^T\sum_{u_s\succ u_t}\kappa(u_s)\,c(u_s)$,
where the inner sum runs over the tuples $u_s$ of
descendants of $u_t$ at stage $s$. By the second expression in~\eqref{eq:bary-cost},
\begin{equation*}
F_t(u_t)=\sum_{k<l}\lambda_k\lambda_l\sum_{s=t+1}^T\ \sum_{i^k_s,\,i^l_s}\kappa_{kl}(i^k_s,i^l_s)\,\big\|x^k_{i^k_s}-x^l_{i^l_s}\big\|^2,
\end{equation*}
where $\kappa_{kl}$ is the marginal of $\kappa$ on the entries $k$ and $l$. By~\cite[Lemma~A.2]{acciaio2024multicausal}, $\kappa_{kl}$ is a bicausal coupling, that is, it
satisfies~\eqref{eq:C1} and~\eqref{eq:C2} for the
subtrees below $u^k_t$ and $u^l_t$. Hence the inner double sum is at least
$F^{kl}_t(u^k_t,u^l_t)$, which gives the first inequality. The second inequality
is Proposition~\ref{prop:future}(ii) for each pair.
\endproof

In the lazy DPP, the cost of a child tuple whose value is not yet computed is bounded by the
first lower bound in~\eqref{eq:pair-lb}, $\sum_{k<l}\lambda_k\lambda_lF^{kl}_{t+1}(u^k_{t+1},u^l_{t+1})$.
The values $F^{kl}$ are computed by Algorithm~\ref{alg:lazy} for the pair of trees $k$ and $l$, with the
bounds of Section~\ref{sec:bounds}, only at the node pairs that occur in visited tuples, and stored
for reuse. For $d=1$, the OT
problems at stage $T-1$ are solved by the comonotone coupling, given by an $N$-way north-west
corner rule after sorting the states~\cite{carlier2003class}, which is also optimal for every
pair, so the first inequality in~\eqref{eq:pair-lb} is an equality at $t=T-1$.

\par\noindent\tb{Size of the barycenter.}
By~\cite[Lemma~3]{anderes2016discrete}, a vertex solution of each OT problem
in~\eqref{eq:tuple-dpp} has at most $\sum_k|(u^k_t)^+|-N+1$ positive entries. Hence, if every node
has $\eta$ children and every $\pi^*_{t+1}(\cdot\mid u_t)$ is a vertex solution, $Y^*$ has at most $(N\eta-N+1)^t$
nodes at stage $t$, among the $\eta^{Nt}$ tuples of $\cU_t$. The lazy DPP solves OT problems at these
tuples and at the tuples that lie in the support of an earlier iterate but not in the final support, and the latter are few
when the bounds~\eqref{eq:pair-lb} are tight, whereas the full DPP solves $\eta^{Nt}$ OT problems at
stage $t$.

\par\noindent\tb{Implementation.}
Each OT problem in~\eqref{eq:tuple-dpp} is a multimarginal transportation problem with
$\prod_km_k$ variables and $\sum_km_k$ marginal constraints, whose bases have $\sum_km_k-N+1$
columns. In our experiments, it has at most $162$ variables, and its bases have at most $10$ columns.
We solve it by a dense primal revised simplex method with Dantzig's pricing rule over all columns,
which stores only the costs and the indices of the columns and keeps an explicit inverse of the
basis. For each tuple, it starts from the north-west corner solution on the states sorted by their
first coordinate. When the lazy DPP replaces lower bounds in the support by computed values, only
costs increase, so the method restarts from the previous optimal basis of the same problem, which remains
feasible. Since these problems are small, we do
not use the support identification of Section~\ref{sec:otsolve}. Since each node tuple has a single
parent tuple, its value is computed at most once, and we store only the optimal transition plans of
the tuples in the support for the construction of $Y^*$.

\subsection{Scenario tree reduction}\label{sec:app-reduction}
Scenario tree reduction replaces a large scenario tree $X$ by a smaller
tree $Y$ with a small nested distance to $X$, so that a multistage
stochastic program can be solved on $Y$~\cite{horejsova2020evaluation,mimouni2024scenario}.
Greedy reduction methods modify $Y$ by local moves and choose the move with the smallest nested
distance. We use two moves: merging two sibling nodes into one node, whose transition probability
is the sum of theirs, whose state is their probability-weighted mean and whose children are the
children of both, and deleting a leaf that has a sibling, after which the transition probabilities of
its siblings are renormalized. In a merge, the transition probabilities of the children are
multiplied by the share of their parent in the sum. Each step therefore
evaluates the nested distance between $X$ and every candidate tree $Y'$.
Horej\v{s}ov\'a et al.~\cite{horejsova2020evaluation} report that
reductions based on the nested distance take from minutes to their
time limit of one day for trees with $1000$ to $10000$ scenarios.

Most node pairs have the same future values for all candidates. To detect them, we assign to
every node a content key: leaves have the key $0$, and the key of a node $j_t$ at stage $t<T$ is the
multiset ${\rm key}(j_t) \coleq\{(Q(j'\mid j_t),y_{j'},\mathrm{key}(j'))\mid j'\in j_t^+\}$ of the transition probabilities, states and keys of its children, 
and in the same way for $X$. Equal keys mean
equal subtrees up to a relabelling of the children. A move modifies $Y$ at one node, the merged
node or the parent of the deleted leaf, which we call the modified node.

\begin{proposition}[Reuse of future values]\label{prop:reuse}
Let the cost be~\eqref{eq:stagecost}. The following statements hold.
\textup{(i)}~If $\mathrm{key}(i_t)=\mathrm{key}(\tilde\imath_t)$ and $\mathrm{key}(j_t)=\mathrm{key}(\tilde\jmath_t)$, then
$F_t(i_t,j_t)=F_t(\tilde\imath_t,\tilde\jmath_t)$, where the pairs may belong to different trees. \textup{(ii)}~After a move, only the modified node and its ancestors can change their keys. Hence the
future values of all node pairs $(i_t,j_t)$ of $X$ and $Y'$ are those of pairs of $X$ and $Y$, except
for at most $|\cI_t|$ pairs at each stage $t$, whose second node is the modified node or one of its
ancestors.
\end{proposition}
\beginproof
(i) By Proposition~\ref{prop:future}(i), $F_t(i_t,j_t)$ depends only on the states and transition
probabilities of the descendants of $i_t$ and $j_t$, which are determined by the two keys.
(ii) A move changes the multisets of children of the modified node and of its parent only, so
it changes the subtrees of the modified node and of its ancestors only. At each stage, at most one of these nodes lies, and it forms
$|\cI_t|$ pairs with the nodes of $X$. The other pairs have the keys of pairs of $X$ and $Y$, and (i)
applies.
\endproof

The incremental lazy DPP evaluates the candidates of a step as follows. We store, under the pair of keys and the stage, the computed future values of the pairs whose keys
occur in $X$ and in the current tree $Y$, and those of the accepted candidate.
For a candidate $Y'$, we run Algorithm~\ref{alg:lazy} from the root pair and look up every visited child
pair first, so that the stored values are entries of the set $A$. By
Proposition~\ref{prop:lazy}, the result is the nested distance between $X$ and $Y'$. By
Proposition~\ref{prop:reuse}(ii), OT problems are solved only at the visited pairs whose second node
has changed and at the pairs that no earlier evaluation has visited.

\section{Numerical experiments}\label{sec:numerical}
We evaluate the time and memory of our methods on adapted OT, adapted barycenters and scenario tree reduction.

\subsection{Experimental settings}\label{sec:experimental-settings}
\par\noindent\tb{Computational environment.}
Our methods are implemented in C++ and called from Python 3.10.12. All experiments are run on one
machine with an Intel Xeon w7-2595X processor and 503 GiB of memory. Each run is given $8$ physical
cores, at most $64$\,GiB of memory and a time limit of $3600$ seconds. The compared methods are run
with the implementations of their authors and their default parameters, with $8$ threads where these
implementations support multithreading, and they use Gurobi 13.0.3, HiGHS 1.15.1 and Julia 1.10.13.
On all reported instances, the optimal values returned by all methods agree to a relative difference
of at most $3\times10^{-14}$.

\par\noindent\tb{Compared methods.}
For every problem, our Lazy-DPP (Lazy in the tables) uses the lower bounds of
Section~\ref{sec:bounds} and the OT solver of Section~\ref{sec:otsolve}: Algorithm~\ref{alg:lazy} for
adapted OT and the methods of Sections~\ref{sec:bary-lazy}--\ref{sec:app-reduction} for the other
problems. Full-DPP (Full) is the same implementation without the lower bounds and the certificate, so
it solves the OT problem of every node pair or node tuple. For scenario tree reduction,
we also run the incremental Lazy-DPP of Section~\ref{sec:app-reduction} (Incr.), and Lazy-DPP and
Full-DPP are started from scratch for every candidate tree. Table~\ref{tab:tests} lists the existing
methods: the methods of the papers that introduced the families of adapted OT, namely the recursion~\eqref{eq:intro-dpp} with Gurobi for every
OT problem of~\cite{eckstein2024computational,bayraktar2025fitted} (DPP-LP) and the state-of-the-art
solver PNOT~\cite{bontorno2025nested}; the LP~\eqref{eq:intro-mc} solved by Gurobi for adapted
barycenters; and the implementation of~\cite{mimouni2024scenario}
(pyreductree) for scenario tree reduction. We do not solve the LP~\eqref{eq:intro-lp} directly, since the
recursion~\eqref{eq:intro-dpp} is much faster~\cite{eckstein2024computational,bayraktar2025fitted}.

\par\noindent\tb{Table notation.}
Time is reported in seconds. The column \#OT gives the number of OT problems solved by Lazy-DPP and Full-DPP, including those
solved in closed form, and for Lazy-DPP also those whose value is given by an exact lower bound and
the problems solved again. For Full-DPP, it is the number of OT problems of the full recursion,
and for adapted barycenters it includes the OT problems between pairs
of the given trees that Lazy-DPP solves for its lower bounds. The columns Ratio give the time and \#OT of
Full-DPP divided by those of Lazy-DPP, or of the incremental Lazy-DPP in Table~\ref{tab:reduce-loop}. $T$ is the number of stages, and $m$ and $n$ are the numbers of
leaves of the two trees. For adapted barycenters, $N$ is the number of given trees, $m$ is the largest
number of leaves among them, and $|Y^*|$ is the number of leaves of the barycenter $Y^*$. The letters
K, M, G and T denote $10^3$, $10^6$, $10^9$ and $10^{12}$. An underlined time indicates that the method reached the
time limit, and ML that it reached the memory limit.
Table~\ref{tab:tests} summarizes the test problems.

\begin{table}[!htbp]
\centering
\footnotesize
\caption{Test problems and compared methods.}\label{tab:tests}
\begin{tabular}{lllllll}
\toprule
Problem & Family & Source & $T$ & $m,n$ & Cost & Compared methods\\
\midrule
AOT& Binary & \cite{bayraktar2025fitted} & 16--20 & 65.5K--1.0M & $r=2$ & Full-DPP, DPP-LP \\
 & Lattice & \cite{eckstein2024computational} & 3 & 640.0K--10.2M & $c_2$ & Full-DPP, DPP-LP \\
 & OU & \cite{bontorno2025nested} & 5 & 218--1.1K & $r=2$ & Full-DPP, PNOT \\
 & Gauss & \cite{bontorno2025nested} & 4 & 8.0K--511.9K & $r=2$ & Full-DPP, PNOT \\
 & FakeBM & \cite{bontorno2025nested} & 3 & 18.3K--27.8M & $r=2$ & Full-DPP, PNOT \\[3pt]
AWB & Uniform & \cite{mimouni2024scenario} & 10--11 & 512--1.0K & \eqref{eq:bary-cost} & Full-DPP, Gurobi \\
 & ScenTrees & \cite{kirui2020scentrees} & 7--14 & 144--52.5K & \eqref{eq:bary-cost} & Full-DPP, Gurobi \\
 & Martingale & \cite{cox1979option} & 10--14 & 1.0K--16.4K & \eqref{eq:bary-cost} & Full-DPP, Gurobi \\
 & AR & \cite{gunasingam2026barycenters} & 16 & 65.5K & \eqref{eq:bary-cost} & Full-DPP, Gurobi \\[3pt]
STR & Regular & \cite{horejsova2020evaluation} & 4, 5 & 1.0K--100.0K & $r=2$ & Full-DPP, pyreductree\\
 & Random & \cite{qu2021entropic} & 4, 5 & 6.1K--21.8K & $r=2$ & Full-DPP, pyreductree\\
\bottomrule
\end{tabular}
\end{table}

\subsection{Adapted optimal transport}\label{sec:num-aot}
We use the five families of adapted OT in Table~\ref{tab:tests}, taken from published experiments,
generated by the implementations of the corresponding papers and described in
Appendix~\ref{app:tests}. Table~\ref{tab:aot} reports three instances of each family.

\begin{table}[!htbp]
\centering
\footnotesize
\caption{Results for adapted OT problems. Other is the method given below the family name.}\label{tab:aot}
\setlength{\tabcolsep}{4pt}
\begin{tabular}{lrrrrrrrrrr}
\toprule
Family & $T$ & $m$ & $n$ & \multicolumn{3}{c}{Time (s)} & \multicolumn{2}{c}{\#OT} & \multicolumn{2}{c}{Ratio} \\
\cmidrule(lr){5-7}\cmidrule(lr){8-9}\cmidrule(lr){10-11}
& & & & Lazy & Full & Other & Lazy & Full & Time & \#OT \\
\midrule
Binary & 16 & 65.5K & 65.5K & 0.4 & 5.6 & \underline{3600.0} & 60.2M & 1.43G & 14.0 & 23.8 \\
\textit{DPP-LP} & 18 & 262.1K & 262.1K & 3.4 & 103.4 & \underline{3600.0} & 614M & 22.9G & 30.3 & 37.3 \\
 & 20 & 1.0M & 1.0M & 29.4 & 1390.8 & \underline{3600.0} & 5.76G & 367G & 47.4 & 63.7 \\[5pt]
Lattice & 3 & 640.0K & 640.0K & 0.9 & 20.2 & \underline{3600.0} & 2.00K & 39.8K & 22.1 & 19.9 \\
\textit{DPP-LP} & 3 & 2.6M & 2.6M & 0.9 & 22.4 & \underline{3600.0} & 1.50K & 40.0K & 24.8 & 26.6 \\
 & 3 & 10.2M & 10.2M & 1.5 & 23.6 & \underline{3600.0} & 1.30K & 40.0K & 16.0 & 30.7 \\[5pt]
OU & 5 & 218 & 626 & 1.7 & 34.8 & 137.0 & 188K & 404K & 20.2 & 2.14 \\
\textit{PNOT} & 5 & 284 & 826 & 5.5 & 107.4 & 482.6 & 285K & 727K & 19.6 & 2.55 \\
 & 5 & 367 & 1.1K & 14.8 & 253.6 & ML & 468K & 1.19M & 17.1 & 2.54 \\[5pt]
Gauss & 4 & 128.0K & 127.6K & 15.2 & 755.1 & ML & 1.77G & 13.3G & 49.6 & 7.53 \\
\textit{PNOT} & 4 & 255.9K & 255.2K & 75.1 & 2954.6 & ML & 6.59G & 50.8G & 39.4 & 7.71 \\
 & 4 & 511.9K & 510.3K & 357.6 & \underline{3600.0} & ML & 25.1G & 194G & $>$10.0 & 7.70 \\[5pt]
FakeBM & 3 & 237.4K & 2.8M & 7.9 & 612.2 & ML & 617M & 10.9G & 77.7 & 17.6 \\
\textit{PNOT} & 3 & 578.1K & 9.3M & 63.6 & \underline{3600.0} & ML & 4.14G & 62.1G & $>$56.6 & 15.0 \\
 & 3 & 1.3M & 27.8M & 456.9 & \underline{3600.0} & ML & 23.0G & 302G & $>$7.88 & 13.1 \\
\bottomrule
\end{tabular}
\end{table}

As shown in Table~\ref{tab:aot}, Lazy-DPP is faster than Full-DPP on every instance, by up to $78$ times
when Full-DPP finishes, and it solves the three instances on which Full-DPP reaches the time limit, such
as the trees built from $3\times10^7$ paths of FakeBM in less than eight minutes. On Binary, Lattice, Gauss
and FakeBM, it solves $7.5$ to $64$ times fewer OT problems than Full-DPP. On FakeBM, most of the OT
problems counted for Lazy-DPP are solved in closed form or given by exact lower bounds, and on the trees built from
$3\times10^6$ paths, only $5.9\times10^3$ of them have at least two rows and two columns, whereas
Full-DPP solves $7.1\times10^9$ such OT problems. On Binary, the number of OT problems is $24$ to $64$ times
smaller than that of the full recursion.
In Table~\ref{tab:aot}, the existing methods solve only the two smaller OU instances, on which Lazy-DPP is about $80$ to $90$ times and Full-DPP about $4$ times faster than PNOT, and they reach the time or memory limit on all other instances. Lazy-DPP requires at most $2.1$\,GiB of memory, whereas PNOT requires about $27$\,GiB. On Lattice, the times hardly grow with $n_b$, since merging the nodes whose subtrees have the same transition probabilities and states, which have the same future values, leaves at most $200$ and $399$ nodes at the last two stages.

\begin{figure}[!htbp]
\centering
\adjustbox{max width=\linewidth}{\begin{tikzpicture}
\begin{groupplot}[group style={group size=3 by 1,horizontal sep=1.2cm},
  width=5.2cm,height=4.6cm,xmode=log,ymode=log,ymin=0.02,ymax=12000,
  tick label style={font=\scriptsize},label style={font=\footnotesize},title style={font=\footnotesize},
  legend style={font=\scriptsize,draw=none,fill=none},
  every axis plot/.append style={line width=0.9pt,mark size=1.6pt}]
\nextgroupplot[title={Binary},xlabel={leaves $m$},ylabel={time (s)},
  legend to name=scalinglegend,legend columns=4]
\addplot[cHi,mark=*] coordinates {(65536,0.399)(131072,1.202)(262144,3.414)(524288,11.42)(1048576,29.37)};
\addlegendentry{Lazy-DPP}
\addplot[cMu,mark=square*] coordinates {(65536,5.582)(131072,23.47)(262144,103.4)(524288,340.2)(1048576,1391)};
\addlegendentry{Full-DPP}
\addlegendimage{black!60,mark=triangle*,line width=0.9pt,mark size=1.6pt}
\addlegendentry{existing method}
\addplot[black!40,dashed,line width=0.6pt,mark=none,domain=5e4:1.6e6] {3600};
\addlegendentry{time limit}
\addplot[black!60,only marks,mark=triangle,mark size=2.2pt] coordinates {(65536,3600)};
\nextgroupplot[title={Gauss},xlabel={leaves $m$}]
\addplot[cHi,mark=*] coordinates {(8000,0.142)(16000,0.374)(32000,0.935)(64000,3.073)(128000,15.23)(256000,75.05)(512000,357.6)};
\addplot[cMu,mark=square*] coordinates {(8000,4.543)(16000,13.97)(32000,50.31)(64000,185.4)(128000,755.1)(256000,2955)};
\addplot[black!60,mark=triangle*] coordinates {(8000,4.44)(16000,15.31)(32000,56.23)(64000,248.47)};
\addplot[black!40,dashed,line width=0.6pt,mark=none,domain=6000:7e5] {3600};
\addplot[cMu,only marks,mark=square,mark size=2.2pt] coordinates {(512000,3600)};
\addplot[black!60,only marks,mark=triangle,mark size=2.2pt] coordinates {(128000,3600)};
\nextgroupplot[title={FakeBM},xlabel={sample paths}]
\addplot[cHi,mark=*] coordinates {(1e5,0.0877)(3e5,0.230)(1e6,1.112)(3e6,7.875)(1e7,63.56)(3e7,456.9)};
\addplot[cMu,mark=square*] coordinates {(1e5,4.138)(3e5,19.16)(1e6,106.3)(3e6,612.2)};
\addplot[black!60,mark=triangle*] coordinates {(1e5,22.71)(3e5,152.42)(1e6,1248.58)};
\addplot[black!40,dashed,line width=0.6pt,mark=none,domain=5e4:6e7] {3600};
\addplot[cMu,only marks,mark=square,mark size=2.2pt] coordinates {(1e7,3600)(3e7,3600)};
\addplot[black!60,only marks,mark=triangle,mark size=2.2pt] coordinates {(3e6,3600)};
\end{groupplot}
\node[anchor=north] at ($(group c2r1.south)+(0,-0.9cm)$) {\pgfplotslegendfromname{scalinglegend}};
\end{tikzpicture}}
\caption{Time against the size of the trees. Open marks reached the time or memory limit.}
\label{fig:scaling}
\end{figure}
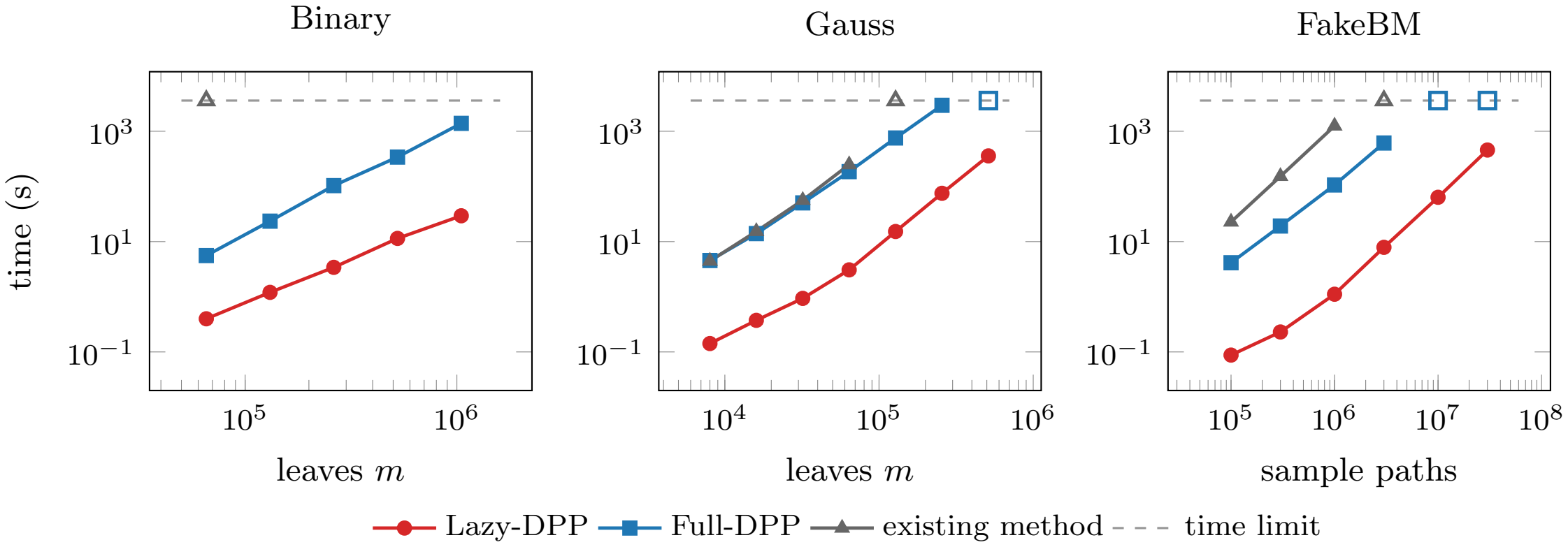

Figure~\ref{fig:scaling} shows the times on Binary, Gauss and FakeBM over a wider range of sizes.
Lazy-DPP is $14$ to $47$ times faster than Full-DPP on Binary, $32$ to $60$ times on Gauss and $47$ to $96$
times on FakeBM, at every size at which Full-DPP finishes, and it solves the largest trees, on which
Full-DPP or the existing methods reach the time or memory limit. On every size solved by an existing method, Lazy-DPP is at least $31$ times faster than it, and Full-DPP is faster except at the smallest Gauss size.

\subsection{Adapted Wasserstein barycenters}\label{sec:num-awb}
We compute adapted barycenters of $N\in\{3,4,5\}$ trees with equal weights $\lambda_k=1/N$. Since
no benchmark instances have been published, we build the trees of four families, described in
Appendix~\ref{app:tests}: the uniform random trees Uniform of the pyreductree package
of~\cite{mimouni2024scenario}, the random trees ScenTrees of~\cite{kirui2020scentrees} with states in
$\R^d$, $d\in\{1,2\}$, the binomial and trinomial martingale trees Martingale~\cite{cox1979option}, and
the AR(1) processes AR of~\cite[Section~8]{gunasingam2026barycenters}.

\begin{table}[!htbp]
\centering
\footnotesize
\caption{Results for adapted barycenters.}\label{tab:awb}
\setlength{\tabcolsep}{4pt}
\begin{tabular}{lrrrrrrrrrrr}
\toprule
Family & $N$ & $T$ & $m$ & $|Y^*|$ & \multicolumn{3}{c}{Time (s)} & \multicolumn{2}{c}{\#OT} & \multicolumn{2}{c}{Ratio} \\
\cmidrule(lr){6-8}\cmidrule(lr){9-10}\cmidrule(lr){11-12}
& & & & & Lazy & Full & Gurobi & Lazy & Full & Time & \#OT \\
\midrule
Uniform & 3 & 11 & 1.0K & 1.0M & 0.2 & 6.3 & ML & 5.28M & 153M & 29.8 & 29.0 \\
 & 5 & 10 & 512 & 10.1M & 7.7 & \underline{3600.0} & ML & 62.4M & 1.13T & $>$466 & 18.2K \\[5pt]
ScenTrees & 5 & 7 & 144 & 97.2K & $<$0.1 & 6.3 & ML & 278K & 91.3M & 101 & 328 \\
$d=1$ & 5 & 11 & 2.9K & 48.4M & 22.8 & \underline{3600.0} & ML & 234M & 1.53T & $>$157 & 6.55K \\
 & 4 & 14 & 7.8K & 1.1G & 177.8 & \underline{3600.0} & ML & 2.70G & 17.7T & $>$20.2 & 6.55K \\[5pt]
ScenTrees & 4 & 9 & 1.3K & 1.3M & 0.7 & 125.0 & ML & 5.38M & 852M & 184 & 158 \\
$d=2$ & 3 & 14 & 52.5K & 186.6M & 39.8 & \underline{3600.0} & ML & 400M & 24.1G & $>$90.3 & 60.3 \\[5pt]
Martingale & 3 & 10 & 1.0K & 1.0M & $<$0.1 & 7.5 & ML & 2.51M & 153M & 76.6 & 61.1 \\
 & 3 & 14 & 16.4K & 268.4M & 10.8 & \underline{3600.0} & ML & 459M & 628G & $>$334 & 1.37K \\[5pt]
AR & 3 & 16 & 65.5K & 65.5K & 161.2 & \underline{3600.0} & ML & 3.31G & 40.2T & $>$22.3 & 12.1K \\
\bottomrule
\end{tabular}
\end{table}

As shown in Table~\ref{tab:awb}, Lazy-DPP is $30$ to $184$ times faster than Full-DPP on the instances
that Full-DPP solves, and at least $20$ times faster, and up to more than $460$ times, on the six instances on which Full-DPP reaches
the time limit. It computes a barycenter with $1.1\times10^9$ leaves in less than three minutes. Lazy-DPP
requires at most $23$\,GiB of memory, whereas the LP of none of these instances fits into $64$\,GiB
with Gurobi. On Martingale with
$N=3$ and $\eta=2$, Lazy-DPP solves the multimarginal OT problems of node tuples only at the nonleaf nodes of $Y^*$, and $Y^*$ attains
the size bound $(N+1)^T = 4^T$ of Section~\ref{sec:barycenter}.

\subsection{Scenario tree reduction}\label{sec:num-reduction}
We test the greedy reduction of Section~\ref{sec:app-reduction} on the seven trees $X$ described
in Appendix~\ref{app:tests}, with $10^3$ to $10^5$ scenarios. Each tree is reduced to about $100$ leaves,
starting from a nested $k$-means clustering with about $500$ leaves, and each greedy step evaluates the
nested distance of every candidate move.

Table~\ref{tab:reduce-loop} reports the evaluation of all candidates of the first step, where the
times of Full-DPP and pyreductree are estimated from random candidates, and the total time of the whole
greedy reduction with the incremental Lazy-DPP.

\begin{table}[!htbp]
\centering
\footnotesize
\caption{Results for scenario tree reduction. The times and \#OT are for the first greedy step, and Total is the time of the whole greedy reduction with the incremental Lazy-DPP.}\label{tab:reduce-loop}
\setlength{\tabcolsep}{2.3pt}
\begin{adjustbox}{max width=\linewidth}
\begin{tabular}{llrrrrrrrrrrrr}
\toprule
Family & Branching & $m$ & $n$ & \multicolumn{4}{c}{First step (s)} & \multicolumn{3}{c}{\#OT} & \multicolumn{2}{c}{Ratio} & Total \\
\cmidrule(lr){5-8}\cmidrule(lr){9-11}\cmidrule(lr){12-13}
& & & & Incr. & Lazy & Full & pyreductree & Incr. & Lazy & Full & Time & \#OT & (s) \\
\midrule
Regular & 20-5-5-2 & 1.0K & 100 & 0.4 & 2.7 & 120.5 & \underline{3600.0} & 811K & 43.7M & 181M & 324 & 224 & 29.7 \\
 & 25-10-10-4 & 10.0K & 100 & 0.5 & 5.8 & 441.4 & \underline{3600.0} & 2.44M & 115M & 889M & 873 & 365 & 32.4 \\
 & 50-20-10-10 & 100.0K & 100 & 1.3 & 24.3 & 827.5 & \underline{3600.0} & 7.63M & 326M & 3.55G & 658 & 466 & 88.6 \\
 & 20-10-10-10-5 & 100.0K & 100 & 1.1 & 42.3 & 3275.9 & \underline{3600.0} & 9.84M & 945M & 9.40G & 3.01K & 956 & 123.5 \\
 & 10-10-10-100 & 100.0K & 100 & 0.5 & 24.1 & 219.0 & \underline{3600.0} & 1.28M & 62.2M & 356M & 433 & 277 & 42.9 \\[5pt]
Random & random & 6.1K & 96 & 0.1 & 2.4 & 90.6 & \underline{3600.0} & 278K & 26.6M & 137M & 752 & 492 & 11.8 \\
 & random & 21.8K & 100 & 0.5 & 10.2 & 271.3 & \underline{3600.0} & 2.13M & 184M & 657M & 528 & 309 & 39.1 \\
\bottomrule
\end{tabular}
\end{adjustbox}
\end{table}

As shown in Table~\ref{tab:reduce-loop}, the incremental Lazy-DPP evaluates all candidates of a step
within about one second. It is more than $2700$ times faster than pyreductree, which reaches the time limit, and
$324$ to $3010$ times faster than Full-DPP. The whole greedy reduction, with $390$ to $1014$ steps,
takes less time than one step of Full-DPP on every tree. For a candidate, it solves a median of
$0.7$ to $1.7$ percent of the OT problems of Lazy-DPP, because equal subtrees are evaluated once
and the values of other candidates are reused by Proposition~\ref{prop:reuse}. The reduced trees have nested
distances $1.8$ to $44$ percent below those of the nested clustering with as many leaves.

\section{Conclusions}\label{sec:conclusion}
We have developed Lazy-DPP, a certified lazy dynamic programming method for adapted OT on scenario
trees. It solves OT problems only at the node pairs used by the current optimal transition plans
and returns the optimal value and an optimal solution for any valid lower bounds. When the lower bounds are sufficiently accurate, it solves at
most two OT problems at each node pair reached by the optimal solution. Hence it visits at most
$(2\eta-1)^t$ node pairs at stage $t$ instead of $\eta^{2t}$ when every node has $\eta$ children. Together with a solver tailored to the small OT problems, it is much faster than other existing
methods and the full recursion, and it extends to adapted barycenters and
scenario tree reduction. Sharper lower bounds for costs that are not stage-additive and a GPU
implementation are left for future work.

\section*{Declaration of generative AI and AI-assisted technologies}
During the preparation of this work, the authors used Anthropic Claude Code to assist with drafting
the manuscript, checking mathematical arguments, 
and developing numerical code. The authors assume
responsibility for all content.

\bibliographystyle{siamplain}
\bibliography{siam-refs}

\appendix
\section{Test problems}\label{app:tests}
The sources, horizons, sizes and costs are listed in Table~\ref{tab:tests}.

\par\noindent\tb{Adapted OT.}
The binary trees Binary~\cite[Section~5.2.1]{bayraktar2025fitted} discretize two Gaussian random
walks with initial values $1$ and $2$ and volatilities $1$ and $0.5$, and the two children of each node
are the centers of a $2$-means clustering of $200$ samples of the next state. The random Markov trees
Lattice~\cite[Section~6.3]{eckstein2024computational} have two nontrivial stages after the initial one,
$n_b\in\{800,1600,3200\}$ children per node, integer states with range $W=100$ and the cost
$c_2(x,y)=\sin(xy)+|x-y|/W$ at each stage, and we merge the nodes whose subtrees have the same
transition probabilities and states. For the adapted empirical measures OU, FakeBM and
Gauss~\cite{bontorno2025nested}, we sample $S$ paths of two Gaussian processes, round the states to a
grid of mesh $S^{-1/T}$ and merge common prefixes into a tree~\cite{backhoff2022estimating}, using PNOT.
OU uses two Ornstein--Uhlenbeck processes, which model the short rate in the Vasicek model, with time step $0.2$ and volatilities $1$ and $3$, and the
Markov version of the adapted empirical measure, with $S\in\{3\cdot10^7,10^8,3\cdot10^8\}$. FakeBM
compares a Brownian motion at the times $0.1$, $0.5$ and $1$ with the fake Brownian motion
of~\cite{bontorno2025nested} with $(\delta,\tau)=(0.1,0.5)$, generated by the lower triangular matrix
with rows $(\sqrt\delta)$, $\big(\frac{\tau-\delta+(1-\tau)\sqrt\delta}{1-\delta},\frac{(1-\tau)(\tau-\delta)}{\sqrt\tau(1-\delta)}\big)$
and $(1,0,0)$, with $S=10^5,3\cdot10^5,\ldots,3\cdot10^7$. Gauss uses the Gaussian processes of the
PNOT example with the lower triangular Cholesky factors $K_X$ and $K_Y$ with rows $(1)$, $(2,2)$, $(1,1,3)$,
$(2,2,1,2)$ and $(1)$, $(2,1)$, $(3,2,1)$, $(4,3,2,1)$, with $S=8000,16000,\ldots,512000$. For
$\mu=N(\bar x,K_XK_X^\top)$ and $\nu=N(\bar y,K_YK_Y^\top)$ on $\R^T$, \cite[Theorem~1.1]{gunasingam2024adapted} gives
\begin{equation}\label{eq:gauss}
\AW_2^2(\mu,\nu)=\|\bar x-\bar y\|^2+\|K_X\|_F^2+\|K_Y\|_F^2-2\big\|\operatorname{diag}(K_X^\top K_Y)\big\|_1,
\end{equation}
which equals $6.4838500$ for OU and $17$ for Gauss. These are the limits as $S\to\infty$, not the
optimal values of the finite instances. The optimal values computed by Lazy-DPP are $6.48644$,
$6.48422$ and $6.48494$ for OU, and they decrease from $18.03$ to $17.10$ as $S$ grows for Gauss. When the source includes a deterministic initial state in the
cost, this state becomes our stage~$1$, so that the optimal value of~\eqref{eq:intro-lp} equals the
value reported by the source.

\par\noindent\tb{Adapted barycenters.}
All trees of an instance have the same horizon $T$, and the weights are $\lambda_k=1/N$. Uniform uses
the generator \texttt{generate\_uniform\_tree} of pyreductree~\cite{mimouni2024scenario} with $\eta$
children per node and depth $T-1$, states drawn uniformly from $[-10,10]$ and Dirichlet leaf probabilities. ScenTrees
uses the random trees of~\cite{kirui2020scentrees}, in which the number of children is drawn once per
stage from $\{1,2,3\}$, the transition probabilities are drawn uniformly from $[0.3,1]$ and normalized,
and the states are standard normal in $\R^d$. Martingale uses the non-recombining trees
$S_{t+1}=S_tf_{t+1}$ with $S_0=1$, time step $1/T$ and volatilities $\sigma_k=0.1k$, which are the
binomial trees of~\cite{cox1979option} with $f\in\{1/u,u\}$, $u=e^{\sigma_k\sqrt{1/T}}$ and the
probability $(1-1/u)/(u-1/u)$ of $f=u$ for $\eta=2$, and trinomial trees with $f\in\{1/u,1,u\}$,
$u=e^{\sigma_k\sqrt{3/T}}$, probability $2/3$ for the middle child and the probabilities
$p\coleq(1-1/u)/(3(u-1/u))$ of $f=u$ and $1/3-p$ of $f=1/u$ for $\eta=3$. Hence
$\mathbb E[f_{t+1}]=1$, and these trees are martingales. These are the trees used to price options on an asset with volatility $\sigma_k$, so their barycenter combines asset models with different volatilities. AR uses the first $N$ of the AR(1) processes $X^k_1=\sigma_k\varepsilon_1$,
$X^k_t=\alpha_kX^k_{t-1}+\sigma_k\varepsilon_t$ of~\cite[Section~8]{gunasingam2026barycenters} with
$\alpha=(0.92,-0.92,0.85,-0.85,0.75)$, $\sigma=(1,1,1.3,1.3,0.8)$ and innovations $\pm1$ with
probability $1/2$.

\par\noindent\tb{Scenario tree reduction.}
The states follow a Gaussian random walk with $d=1$. The Regular trees have the branching
$20$-$5$-$5$-$2$ and $25$-$10$-$10$-$4$ of~\cite{horejsova2020evaluation}, and $50$-$20$-$10$-$10$,
$20$-$10$-$10$-$10$-$5$ and $10$-$10$-$10$-$100$. The Random trees, in which the number of children of
each node is random, have $6137$ and $21768$ leaves. The tree with $6137$ leaves is reduced to $96$
leaves, since its shape admits no nested clustering with $100$ leaves, starting from a clustering with
$251$ leaves.

\end{document}